\documentclass[12pt,letterpaper,leqno]{amsart}
\usepackage[T1]{fontenc}
\usepackage{lmodern,microtype}
\usepackage{amssymb,mathtools,enumitem,booktabs,tabularx,array}
\usepackage{tikz,needspace,float,capt-of}
\usepackage[colorlinks=true,linkcolor=red,citecolor=blue,urlcolor=red]{hyperref}
\hypersetup{
  pdftitle={Nonexistence threshold for the Lane--Emden equation driven by a mixed local-nonlocal operator},
  pdfauthor={Xifeng Su, Yuanhong Wei, Shasha Xu},
  pdfkeywords={mixed local-nonlocal operator, Lane--Emden equation, critical exponents, finite-energy solutions, method of moving spheres}
}
\numberwithin{equation}{section}
\newtheorem{theorem}{Theorem}[section]
\newtheorem{proposition}[theorem]{Proposition}
\newtheorem{lemma}[theorem]{Lemma}

\theoremstyle{definition}\newtheorem{definition}[theorem]{Definition}
\newtheoremstyle{boldremark}
  {.5\topsep}{.5\topsep}{\normalfont}{}{\bfseries}{.}{5pt plus 1pt minus 1pt}{}
\theoremstyle{boldremark}
\newcommand{\R}{\mathbb R}

\newcommand{\norm}[1]{\lVert#1\rVert}
\newcommand{\dd}{\,\mathrm d}

\newcolumntype{Y}{>{\raggedright\arraybackslash}X}

\newcommand{\supp}{\operatorname{supp}}

\title[Nonexistence threshold for the mixed Lane--Emden equation]
  {Nonexistence threshold for the\\
   Lane--Emden equation driven by a\\
   mixed local-nonlocal operator}

\author{Xifeng Su}
\address{School of Mathematical Sciences\\
Beijing Normal University, No. 19, XinJieKouWai St., HaiDian District,
Beijing 100875, P. R. China}
\email{xfsu@bnu.edu.cn\\billy3492@gmail.com}

\author{Yuanhong Wei}
\address{School of Mathematics, Jilin University,
No. 2699, Qianjin St., Changchun 130012, P. R. China}
\email{weiyuanhong@jlu.edu.cn}

\author{Shasha Xu}
\address{School of Mathematical Sciences\\
Beijing Normal University, No. 19, XinJieKouWai St., HaiDian District, Beijing 100875, P. R. China\newline
Department of Mathematics \& MoD,
Friedrich-Alexander-Universit\"at
Erlangen-N\"urnberg (FAU),
Cauerstra\ss e 11, 91058 Erlangen, Germany}
\email{ssxu@mail.bnu.edu.cn\\lucky.xu@fau.de}


\begin{document}
\begin{abstract}
We study the existence and nonexistence of positive classical
solutions of the mixed Lane--Emden equation in the whole space
\[
-\Delta u+(-\Delta)^s u=u^p \quad\text{in }\mathbb R^n,
\]
where $n\geqslant 3$, $0<s<1$ are given and $p>0$ is a parameter.

We prove that the fractional Sobolev exponent
$p_s=\frac{n+2s}{n-2s}$ is the nonexistence threshold
for positive classical solutions. More precisely, there
exists no positive classical solution for $0<p\leqslant p_s$,
while for every $p>p_s$, we construct a bounded positive
classical solution which is nonincreasing in $|x|$.
Thus, we give a complete classification of the exponent $p>0$ for the existence and nonexistence results.

Furthermore, finite energy solutions are also studied. We obtain a second threshold $p_1=\frac{n+2}{n-2}$, which divides the existence interval of $p$ into a region for finite energy solutions and a region for infinite energy ones. 
Namely, we show that positive classical solutions with finite energy exist if and only if \(p_s<p<p_1\).

\end{abstract}
\maketitle

\setcounter{tocdepth}{2}
\begingroup
\makeatletter
\renewcommand{\l@section}{\@tocline{1}{1pt}{0pt}{1.8em}{\bfseries}}
\renewcommand{\l@subsection}{\@tocline{2}{0pt}{1.8em}{2.4em}{}}
\renewcommand{\tocsection}[3]{\makebox[1.8em][l]{\@ifnotempty{#2}{#2.}}#3}
\renewcommand{\tocsubsection}[3]{\makebox[2.4em][l]{#2.}#3}
\makeatother
\addtolength{\baselineskip}{-1pt}
\tableofcontents
\par\removelastskip
\endgroup

\section{Introduction}\label{sec:opening}
The Lane–Emden equation $-\Delta u = u^p$, 
originally arising in the study of polytropic stars~\cite{Lane1870,Emden1907}, is a fundamental model in nonlinear elliptic analysis. It provides a basic framework for investigating existence and nonexistence of positive solutions with respect to the choice of the parameter $p>0$~ (see e.g. \cite{GS,Souplet}).

In this paper, we are concerned with the existence and nonexistence of positive classical
solutions to the following mixed local-nonlocal Lane--Emden equation
\begin{equation}\label{eq:scalar}
 \mathcal L u:=-\Delta u+(-\Delta)^s u=u^p
 \qquad\text{in }\R^n,
\end{equation}
where $n\geqslant3$, $0<s<1$, and $p>0$. 
Here, for $s\in(0,1)$, the fractional Laplacian is defined by
\[
(-\Delta)^s u(x)
=c_{n,s}\,\mathrm{P.V.}\int_{\mathbb R^n}
\frac{u(x)-u(y)}{|x-y|^{n+2s}}\,dy,
\]
where $\mathrm{P.V.}$ denotes the Cauchy principal value and $c_{n,s}=\frac{4^s s\,\Gamma\left(\frac n2+s\right)}{\pi^{n/2}\Gamma(1-s)}$
is the normalization constant. 

Mixed local–nonlocal operators have attracted considerable attention in recent years, see e.g.~\cite{CKSV,BDVV,SVWZ}.
These operators of the form $\mathcal{L} = -\Delta + (-\Delta)^s$, with $s\in (0,1)$
describe the coexistence of classical diffusion and long-range interactions. The local term models Brownian diffusion, while the fractional term accounts for nonlocal jumps, consequently, $-\mathcal{L}$ generates the sum of a Brownian motion and an independent $2s$-stable process.

Since the Laplacian and the fractional Laplacian are of
different orders, equation~\eqref{eq:scalar} lacks scaling
invariance. The Brownian diffusion dominates at short distances and the jump process dominates at large distances. It is therefore
natural to ask which of the two Sobolev exponents \[p_1:=\frac{n+2}{n-2} \text{\quad and\quad} p_s:=\frac{n+2s}{n-2s}\]
determines the threshold for the existence of positive
classical solutions of~\eqref{eq:scalar} in $\R^n$.

The existence and nonexistence of positive solutions to
Lane-Emden equations in $\R^n$ have been extensively studied. More concretely, for the classical Lane--Emden equation
\[
 -\Delta u=u^p \quad\text{in }\R^n,
\]
it is well known that a positive classical solution exists
 if and only if $p\geqslant p_1$ (see, e.g.,~\cite{Fowler1931,GS,CGS,DQ}).
For $1<p<p_1$, the nonexistence of positive classical
solutions was proved by Gidas and Spruck~\cite{GS}.
We also refer to Dai and Qin~\cite{DQ} for the case
$0<p<p_1$. For the fractional Lane--Emden equation
\[
 (-\Delta)^s u=u^p \quad\text{in }\R^n,
\]
the corresponding critical exponent is $p_s$.
For $p\geqslant p_s$, the existence of positive classical solutions was
established in~\cite{Lieb,ACGW}.
For $1<p<p_s$, the nonexistence of positive classical
solutions was proved by Chen, Li and Li~\cite{CLL}.
We also refer to~\cite{DQ} for the case
$0<p<p_s$.

For the mixed operator $\mathcal L$, the corresponding
results are less complete.
Guo, Li and Xie~\cite{GLX} studied
$
 -\Delta u+(-\Delta)^s u\geqslant u^p
 \text{ in }\R^n,
$
and proved that there is no positive distributional
supersolution for $1<p\leqslant q_s:=\frac{n}{n-2s}$.

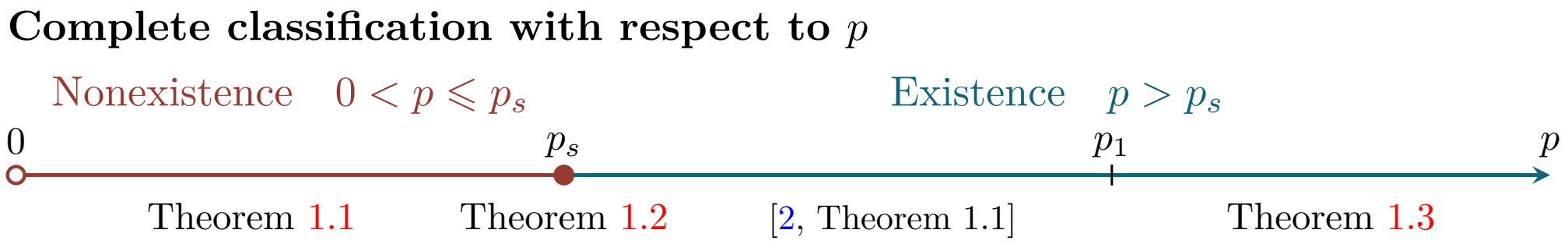
\begin{figure}[H]
\centering
\definecolor{noSol}{HTML}{963C32}
\definecolor{hasSol}{HTML}{12637A}

\resizebox{.87\linewidth}{!}{%
\begin{tikzpicture}[
  x=1cm, y=1pt, inner sep=0pt, outer sep=0pt,
  every node/.style={anchor=base, font=\small},
  marklabel/.style={font=\footnotesize}]
  \coordinate (zero) at (0,0);
  \coordinate (ps)   at (5,0);
  \coordinate (pone) at (10,0);
  \coordinate (tip)  at (14,0);
  \node[anchor=base west,font=\small\bfseries] at (-.08,35)
    {Complete classification with respect to $p$};
  \node[noSol] at (2.5,18) {Nonexistence\quad $0<p\leqslant p_s$};
  \node[hasSol] at (9.5,18) {Existence\quad $p>p_s$};
  \draw[noSol,line width=1pt] (zero) -- (ps);
  \draw[hasSol,line width=1pt,->,>=stealth] (ps) -- (tip);
  \draw[noSol,fill=white,line width=.9pt] (zero) circle (2.2pt);
  \fill[noSol] (ps) circle (2.7pt);
  \draw[line width=.6pt] ([yshift=-2.7pt]pone) -- ([yshift=2.7pt]pone);
  \node[marklabel] at ([yshift=5.5pt]zero) {$0$};
  \node[marklabel] at ([yshift=6.5pt]ps) {$p_s$};
  \node[marklabel] at ([yshift=6.5pt]pone) {$p_1$};
  \node[marklabel] at ([yshift=6.5pt]tip) {$p$};
  \tikzset{every node/.append style={scale=.90}}
  \node at (2.15,-14) {Theorem~\ref{thm:single-main}};
  \node at ([yshift=-14pt]ps) {Theorem~\ref{thm:single-critical}};
  \node at (8,-14) {\footnotesize\cite[Theorem~1.1]{BDQ}};
  \node at (12,-14) {Theorem~\ref{thm:supercritical}};
\end{tikzpicture}%
}
\ifdefined\captionindent\setlength{\captionindent}{0pt}\fi
\makeatletter
\renewcommand{\@captionfont}{\normalfont\fontsize{9}{11}\selectfont}%
\makeatother

\caption{Existence and nonexistence of positive classical
solutions of \eqref{eq:scalar} in $\mathbb R^n$.}
\label{fig:single}
\end{figure}

Recently, Barrios, Del Pezzo and Quaas~\cite{BDQ} established the existence of finite energy solution of \eqref{eq:scalar} for $p_s<p<p_1$, and meanwhile, they raised a conjecture that there is no positive classical solution for $0<p<p_s.$
 First, we verify their conjecture below.
\begin{theorem}\label{thm:single-main} 
 If $0<p< p_s$, equation \eqref{eq:scalar} has no positive classical solutions.
\end{theorem}
Based on this theorem, $p_s$ is the threshold of nonexistence. At the same time, it leaves open whether \eqref{eq:scalar} admits a positive classical solution at $p= p_s.$ We show this critical exponent belongs to the range of nonexistence, that is
\begin{theorem}\label{thm:single-critical}
If $p=p_s$, equation \eqref{eq:scalar} has no positive classical solutions.
\end{theorem}
In order to give a complete classification, we extend the existence result of~\cite{BDQ} in the following. 
\begin{theorem}\label{thm:supercritical}
If $p>p_s$, equation \eqref{eq:scalar} admits a
positive classical solution which is bounded and nonincreasing in $|x|$.
\end{theorem}
Therefore we give a complete classification of the exponents $p>0$ for which \eqref{eq:scalar} admits a positive classical solution. See Figure~\ref{fig:single}.

We next consider the existence of positive classical
solutions of~\eqref{eq:scalar} with finite energy.
To this end, we introduce the energy space
$\mathcal D:=\dot H^1(\R^n)\cap\dot H^s(\R^n)$
endowed with the norm
\[
 \|u\|_{\mathcal D}^2
 :=\|\nabla u\|_{L^2(\R^n)}^2
 +\|(-\Delta)^{s/2}u\|_{L^2(\R^n)}^2.
\]
A solution $u$ of \eqref{eq:scalar} is said to have
\textbf{finite energy} if $u\in\mathcal D$.
The following theorem gives the precise range of $p$
for which such solutions exist.

\begin{theorem}\label{thm:finite-energy}
Equation \eqref{eq:scalar} admits a positive classical solution with
finite energy if and only if $p_s<p<p_1$. Moreover, for any positive classical solution $u$ of
\eqref{eq:scalar},
$
 u\in\mathcal D$ if and only if $u\in L^{p+1}(\R^n).
$
\end{theorem}
Thus, based on~\cite{BDQ}, we give a complete classification of the exponents $p>0$ of positive classical finite energy solutions. See Figure ~\ref{fig:single-powers} below.

\begin{figure}[H]
\centering
\definecolor{noSol}{HTML}{963C32}
\definecolor{hasSol}{HTML}{12637A}

\resizebox{.87\linewidth}{!}{%
\begin{tikzpicture}[
  x=1cm, y=1pt, inner sep=0pt, outer sep=0pt,
  every node/.style={anchor=base, font=\small},
  marklabel/.style={font=\footnotesize}]
  \coordinate (zero) at (0,0);
  \coordinate (ps)   at (5,0);
  \coordinate (pone) at (10,0);
  \coordinate (tip)  at (14,0);
  \node[anchor=base west,font=\small\bfseries] at (-.08,35)
    {Complete classification for finite-energy solutions};
  \node[noSol] at (2.5,18) {Nonexistence\quad $0<p\leqslant p_s$};
  \node[hasSol] at (7.5,18) {Existence\quad $p_s<p<p_1$};
  \node[noSol] at (12,18) {Nonexistence\quad $p\geqslant p_1$};
  \draw[noSol,line width=1pt] (zero) -- (ps);
  \draw[hasSol,line width=1pt] (ps) -- (pone);
  \draw[noSol,line width=1pt,->,>=stealth] (pone) -- (tip);
  \draw[noSol,fill=white,line width=.9pt] (zero) circle (2.2pt);
  \fill[noSol] (ps) circle (2.7pt);
  \fill[noSol] (pone) circle (2.7pt);
  \node[marklabel] at ([yshift=5.5pt]zero) {$0$};
  \node[marklabel] at ([yshift=6.5pt]ps) {$p_s$};
  \node[marklabel] at ([yshift=6.5pt]pone) {$p_1$};
  \node[marklabel] at ([yshift=6.5pt]tip) {$p$};
  \tikzset{every node/.append style={scale=.90}}
  \node at (2.15,-14) {Theorem~\ref{thm:single-main}};
  \node at ([yshift=-14pt]ps) {Theorem~\ref{thm:single-critical}};
  \node at (8,-14) {\footnotesize\cite[Theorem~1.1]{BDQ}};
  \node at (12,-14) {Theorem~\ref{thm:finite-energy}};
\end{tikzpicture}%
}
\ifdefined\captionindent\setlength{\captionindent}{0pt}\fi
\makeatletter
\renewcommand{\@captionfont}{\normalfont\fontsize{9}{11}\selectfont}%
\makeatother

\caption{Existence and nonexistence of positive classical solutions of \eqref{eq:scalar}
with finite energy in $\mathbb R^n$.}
\label{fig:single-powers}
\end{figure}
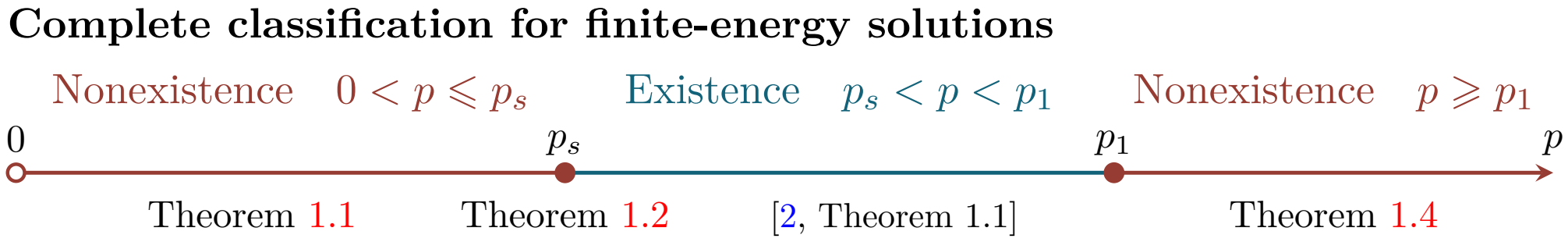

Several results are also known in smooth bounded domains
$\Omega\subset\R^n$. In particular, for the nonexistence results below,
one assumes further that $\Omega$ is star-shaped.
For the Laplacian, the Dirichlet problem admits
a positive classical solution for $1<p<p_1$~\cite{Brezis1986}
and no such solution for $p\geqslant p_1$~\cite{Pohozaev}.
For the fractional Laplacian, the corresponding existence
and nonexistence ranges are $1<p<p_s$~\cite{SV2012,RSfrac,IMS}
and $p\geqslant p_s$~\cite{RSfrac}, respectively.
For the mixed operator $\mathcal L$, the critical exponent
is again $p_1$, with existence for
$1<p<p_1$~\cite{MMV,SVWZ,CSZ} and nonexistence for
$p\geqslant p_1$~\cite{RS}.

In Theorems~\ref{thm:single-main}--\ref{thm:supercritical},
we complete the classification for the mixed equation
\eqref{eq:scalar} in $\R^n$ by settling the remaining cases
$q_s<p\leqslant p_s$ and $p\geqslant p_1$.
Consequently, Table~\ref{tab:radial-background} summarizes the complete existence and nonexistence results for all three operators in both $\Omega$ and $\R^n$ for $p>1$.
\begin{table}[H]
\centering
\caption{The comparison of existence and nonexistence results for positive classical solutions of $Au=u^p$ with $p>1$ in bounded star-shaped domain and the whole space.}
\label{tab:radial-background}
\small
\renewcommand{\arraystretch}{1}
\setlength{\tabcolsep}{1pt}
\begin{tabular*}{\linewidth}
{@{\extracolsep{\fill}}lcccc@{}}
\toprule
 & \multicolumn{2}{c}{Bounded star-shaped domain $\Omega$}
 & \multicolumn{2}{c}{The whole space $\R^n$}\\
\cmidrule(lr){2-3}\cmidrule(lr){4-5}
Operator $A$ & Existence & Nonexistence & Existence & Nonexistence\\
\midrule
$-\Delta$
& $(1,p_1)$
& $[p_1,\infty)$
& $[p_1,\infty)$
& $(1,p_1)$\\

$(-\Delta)^s$
& $(1,p_s)$
& $[p_s,\infty)$
& $[p_s,\infty)$
& $(1,p_s)$\\

$-\Delta+(-\Delta)^s$
& $(1,p_1)$
& $[p_1,\infty)$
& $(p_s,\infty)$
& $(1,p_s]$\\
\bottomrule
\end{tabular*}

 \par\smallskip
 \begin{minipage}{\linewidth}
 \footnotesize
 \end{minipage}
\end{table}

For both $-\Delta$ and $(-\Delta)^s$, the critical exponents
in $\Omega$ and $\R^n$ coincide.
Barrios, Del Pezzo and Quaas~\cite{BDQ}
showed that this duality fails for the mixed operator
$\mathcal L$.
However, Table~\ref{tab:radial-background} reveals an
interesting form of duality, which we call the
\emph{mixed dual property}.
For $p>1$, the existence and nonexistence ranges for
$\mathcal L$ are, respectively, the union and the intersection
of the corresponding ranges for $-\Delta$ and $(-\Delta)^s$.
This property holds in both $\Omega$ and $\R^n$, with the
sole exception of $p=p_s$ in $\R^n$.
Moreover, the existence ranges for $\mathcal L$ in $\Omega$
and $\R^n$ overlap precisely on $(p_s,p_1)$, which is exactly
the range for the existence of positive classical solutions
with finite energy in $\R^n$
(see Theorem~\ref{thm:finite-energy}).

In $\R^n$, the fractional Laplacian determines the critical
exponent $p_s$, while the addition of $-\Delta$ rules out
positive solutions at $p=p_s$.
This is also one of the main difficulties in our proof.
To overcome this, we modify the method of moving
spheres.
For $0<s<\frac12$, we move spheres of the same radius
simultaneously about all centers to derive a two-point
inequality for $\log u$
(see Proposition~\ref{prop:critical-small-s}).
For $\frac12\leqslant s<1$, we compare dilations of the
fundamental solution $\mathcal Z$ to obtain a strictly
positive remainder in the integral method of moving
spheres~\cite{LiSpheres}
(see Proposition~\ref{prop:critical-unrestricted}).
In both cases, the spheres can be moved indefinitely,
forcing $u$ to be constant.

The rest of the paper is organized as follows.
Section~\ref{sec:kernel} presents an integral representation
and a priori estimates for solutions.
In Section~\ref{sec:scalar-problem}, we first establish the
localized Pohozaev identity and several fundamental estimates.
We then prove Theorem~\ref{thm:single-main} in
Subsection~\ref{scalar:nonexistence} and
Theorem~\ref{thm:single-critical} in
Subsection~\ref{scalar:critical}.
Sections~\ref{scalar:existence} and~\ref{scalar:integrability}
are devoted to the proofs of Theorems~\ref{thm:supercritical}
and~\ref{thm:finite-energy}, respectively.

\section{Preliminaries}\label{sec:kernel}
In this section, we give some preliminary results which will be used in the proofs of our main theorems. To formulate \eqref{eq:scalar} in the sense of distributions, we use the following space
\[
 \mathcal L_s=\left\{h\in L^1_{\mathrm{loc}}(\R^n):
 \int_{\R^n}\frac{|h(x)|}{1+|x|^{n+2s}}\,dx<\infty\right\}.
\]

\subsection{Integral representation}\label{sec:heat-kernels}\label{sc:sec:potential}\label{scalar:potential}
We say that $u\in C^2(\R^n)\cap\mathcal L_s$ is a \emph{positive
classical solution} of \eqref{eq:scalar} if $u(x)>0$ and
$\mathcal Lu(x)=u(x)^p$ for every $x\in\R^n$.
We also recall the definition of a distributional solution.

\begin{definition}[Distributional solution]\label{def:weak-solution}
We say that a nonnegative function
$u\in\mathcal L_s\cap L^p_{\mathrm{loc}}(\R^n)$
is a distributional solution of \eqref{eq:scalar} if
\[
\int_{\R^n}u\left[-\Delta\varphi+(-\Delta)^s\varphi\right]\,dx
=\int_{\R^n}u^p\varphi\,dx
\]
for any $\varphi\in C_c^\infty(\R^n)$.
\end{definition}

It is easy to see that the above identity is well defined
since $u\in\mathcal L_s$ and
$
|(-\Delta)^s\varphi(x)|
\leqslant\frac{C_\varphi}{1+|x|^{n+2s}}.
$
Furthermore, every positive classical solution of
\eqref{eq:scalar} is also a distributional solution. 

Let $\mathcal Z$ be the fundamental solution of $\mathcal L$
in $\mathbb R^n$. Its Fourier transform is given by
\[
\widehat{\mathcal Z}(\xi)
=\frac{1}{|\xi|^2+|\xi|^{2s}}
\]
in the sense of tempered distributions.
\begin{lemma}\label{lem:kernel}
Let \(n\geqslant3\) and \(0<s<1\). Then \(\mathcal Z\) is positive, radially symmetric and nonincreasing in \(|x|\) for \(x\ne0\). Moreover,
\[
\begin{aligned}
\frac{c}{|x|^{n-2}}
&\leqslant\mathcal Z(x)\leqslant
\frac{C}{|x|^{n-2}}
&&\text{if }0<|x|\leqslant1,\\[4pt]
\frac{c}{|x|^{n-2s}}
&\leqslant\mathcal Z(x)\leqslant
\frac{C}{|x|^{n-2s}}
&&\text{if }|x|>1.
\end{aligned}
\]
In addition, \(\mathcal Z\in C^2(\mathbb R^n\setminus\{0\})\) and
\begin{equation}\label{eq:green-derivatives}
 |D^j\mathcal Z(x)|\leqslant C\frac{\mathcal Z(x)}{|x|^j},
\qquad x\ne0,\quad j=1,2.
\end{equation}
Here \(c\) and \(C\) are positive constants depending only on \(n\) and \(s\).
\end{lemma}
\begin{proof}
The first part of the lemma follows from
\cite[Theorem~2.6]{SuXu} by rescaling.
To prove \eqref{eq:green-derivatives}, we follow the idea
of the proof of \cite[Lemma~B.3]{DSVZ}. For $\xi\ne0$, set
\[
 q(\xi)=|\xi|^2+|\xi|^{2s},\qquad m(\xi)=\frac{1}{q(\xi)},\qquad
 a_\beta(\xi)=(i\xi)^\beta m(\xi),
\]
where $\beta$ is a multi-index with $j=|\beta|\leqslant2$.
We first show that for any multi-index $\alpha$ and $\sigma\in\{2s,2\}$,
\begin{equation}\label{eq:green-symbol}
 |\partial_\xi^\alpha a_\beta(\xi)|
 \leqslant C_\alpha |\xi|^{j-\sigma-|\alpha|},\qquad \xi\ne0.
\end{equation}
Indeed, we have
$|\partial_\xi^\nu q(\xi)|\leqslant C_\nu|\xi|^{-|\nu|}q(\xi)$.
Since $qm=1$, we obtain, for $|\alpha|\geqslant1$,
\[
 q\,\partial_\xi^\alpha m
 =-\sum_{0<\nu\leqslant\alpha}\binom{\alpha}{\nu}
 (\partial_\xi^\nu q)(\partial_\xi^{\alpha-\nu}m).
\]
It follows by induction on $|\alpha|$ that
$|\partial_\xi^\alpha m(\xi)|\leqslant C_\alpha|\xi|^{-|\alpha|}/q(\xi)$.
Hence, by the Leibniz rule,
\[
 |\partial_\xi^\alpha a_\beta(\xi)|
 \leqslant C_\alpha\sum_{\substack{\nu\leqslant\alpha\\ \nu\leqslant\beta}}
 \frac{|\xi|^{j-|\nu|}|\xi|^{-|\alpha-\nu|}}{q(\xi)}
 \leqslant C_\alpha\frac{|\xi|^{j-|\alpha|}}{q(\xi)}
 \leqslant C_\alpha|\xi|^{j-\sigma-|\alpha|},
\]
where the last inequality follows from $q(\xi)\geqslant|\xi|^\sigma$.

Fix $\chi\in C_c^\infty(B_2)$ such that $0\leqslant\chi\leqslant1$
and $\chi=1$ in $B_1$. For $t>0$, let $\chi_t(\xi)=\chi(\xi/t)$ and
$\mathcal Z_M=\mathcal F^{-1}(m\chi_M)$ for $M>0$. Fix $x\ne0$ and denote $r=|x|$ and $\theta=x/r$. We have
\[
\begin{aligned}
 (2\pi)^n D^\beta\mathcal Z_M(x)
 &=\int_{\R^n}e^{ix\cdot\xi}a_\beta(\xi)\chi_M(\xi)
       \chi_{1/r}(\xi)\dd\xi\\
 &\quad+\int_{\R^n}e^{ix\cdot\xi}a_\beta(\xi)\chi_M(\xi)
       \bigl(1-\chi_{1/r}(\xi)\bigr)\dd\xi\\
 &=: I_1+I_2.
\end{aligned}
\]
Using \eqref{eq:green-symbol} with $\alpha=0$ and $n+j>\sigma$, we get
$
 |I_1|\leqslant C\int_0^{2/r}\rho^{n+j-\sigma-1}\dd\rho
 \leqslant Cr^{\sigma-n-j}.
$
To estimate $I_2$, let $\partial_\theta
=\theta\cdot\nabla_\xi$ and $N=n+3$.
Notice that, for any $k\geqslant1$,
$
 |\partial_\theta^k\chi_t(\xi)|
 \leqslant C_k|\xi|^{-k}.
$
Since $\partial_\theta e^{ix\cdot\xi}
=ir e^{ix\cdot\xi}$, integrating by parts $N$ times
and using \eqref{eq:green-symbol}, we obtain
\[
 |I_2|\leqslant Cr^{-N}
 \int_{1/r}^{\infty}
 \rho^{n+j-\sigma-N-1}\,\dd\rho
 \leqslant Cr^{\sigma-n-j}.
\]
Combining the estimates of $I_1$ and $I_2$, we have
\[
 |D^\beta\mathcal Z_M(x)|
 \leqslant C|x|^{\sigma-n-j},
\]
where $C$ is independent of $M$ and $x$. 

For $M'\geqslant M$, we have
$\chi_{M'}-\chi_M=0$ in $B_M$.
Arguing as in the estimate of $I_2$, we obtain
\[
\begin{aligned}
 |D^\beta(\mathcal Z_{M'}-\mathcal Z_M)(x)|
 &\leqslant Cr^{-N}\int_M^\infty
 \rho^{n+j-\sigma-N-1}\,\dd\rho\leqslant Cr^{-N}M^{n+j-\sigma-N}.
\end{aligned}
\]
Since $n+j-\sigma-N<0$, $\mathcal Z_M$ converges in
$C^2_{\rm loc}(\R^n\setminus\{0\})$ as $M\to\infty$.
On the other hand, by the dominated convergence theorem,
$m\chi_M\to m$ and hence
$\mathcal Z_M\to\mathcal Z$ in the sense of
tempered distributions.
Thus $\mathcal Z\in C^2(\R^n\setminus\{0\})$ and
\[
 |D^\beta\mathcal Z(x)|
 \leqslant C|x|^{\sigma-n-j}.
\]
Taking $\sigma=2$ if $0<|x|\leqslant1$ and
$\sigma=2s$ if $|x|>1$, we obtain
\eqref{eq:green-derivatives} by the lower bounds
for $\mathcal Z$.
\end{proof}

\begin{lemma}\label{lem:comparison}
Let $w\in C^2(\R^n)\cap\mathcal L_s$ be a nonnegative
solution of
$
 \mathcal Lw\geqslant f\text{ in }\R^n,
$
where $0\leqslant f\in C(\R^n)$. Then
\begin{equation}\label{eq:potential-comparison}
 w(x)\geqslant\int_{\R^n}
 \mathcal Z(x-y)f(y)\,\dd y
 \qquad\text{for all }x\in\R^n.
\end{equation}
\end{lemma}
\begin{proof}
Following the proof of \cite[Proposition~2.3]{GLX},
for any $R>0$, let
\[
 f_R=f\mathbf{1}_{B_R},\qquad
 v_R=\mathcal Z*f_R.
\]
Since $f_R$ is bounded and compactly supported,
it follows from Lemma~\ref{lem:kernel} that
$v_R\in C(\R^n)$ and
$
 \lim_{|x|\to\infty}v_R(x)=0.
$
Let $z_R=w-v_R$. Then $z_R\in\mathcal L_s$ and,
by the nonnegativity of $w$,
$
 \liminf_{|x|\to\infty}z_R(x)\geqslant0.
$
Moreover, for any nonnegative
$\varphi\in C_c^\infty(\R^n)$, by the Fubini theorem
and $\mathcal L\mathcal Z=\delta_0$, we have
\[
\begin{aligned}
 \int_{\R^n}z_R\mathcal L\varphi\,\dd x
 &=\int_{\R^n}w\mathcal L\varphi\,\dd x
 -\int_{\R^n}f_R\varphi\,\dd x\geqslant\int_{\R^n}(f-f_R)\varphi\,\dd x
 \geqslant0.
\end{aligned}
\]
It follows from \cite[Lemma~2.2]{GLX} that
$z_R\geqslant0$ a.e. in $\R^n$.
By continuity,
\[
 w(x)\geqslant\int_{B_R}
 \mathcal Z(x-y)f(y)\,\dd y
 \qquad\text{for all }x\in\R^n.
\]
Letting $R\to\infty$ and applying the monotone
convergence theorem, we obtain
\eqref{eq:potential-comparison}.
\end{proof}

\begin{lemma}\label{sc:lem:potential}
Let $n\geqslant3$, $0<s<1$ and $p>0$.
A nonnegative function $u\in\mathcal L_s\cap L^\infty_{\mathrm{loc}}(\R^n)$
is a distributional solution of \eqref{eq:scalar} if and only if 
\begin{equation}\label{sc:eq:representation}
 u(x)=\int_{\R^n}\mathcal{Z}(x-y)\,u(y)^p\,dy
 \qquad\text{for a.e. }x\in\R^n.
\end{equation}
Moreover, if $u\in C(\R^n)$, \eqref{sc:eq:representation} holds for every $x\in\R^n$.
\end{lemma}

\begin{proof}
Suppose first that $\mathcal Lu=u^p$ in the sense of distributions.
Let $\rho_\varepsilon$ be a standard mollifier and set $u_\varepsilon=\rho_\varepsilon*u$.
For each $x\in\R^n$, we have
\[
 \mathcal Lu_\varepsilon(x)
 =\int_{\R^n}u(y)\,(\mathcal L\rho_\varepsilon)(x-y)\,dy
 =(\rho_\varepsilon*u^p)(x).
\]
Since $u_\varepsilon\in C^\infty(\R^n)\cap\mathcal L_s$ is nonnegative,
Lemma~\ref{lem:comparison} yields $u_\varepsilon\geqslant \mathcal{Z}*(\rho_\varepsilon*u^p)$.
Letting $\varepsilon\to0$ and applying the Fatou lemma, we obtain\[
\begin{aligned}
u(x)
&=\lim_{\varepsilon\to0}u_\varepsilon(x)\geqslant\liminf_{\varepsilon\to0}
\int_{\mathbb R^n}\mathcal Z(x-y)
(\rho_\varepsilon*u^p)(y)\,\mathrm dy\geqslant\int_{\mathbb R^n}\mathcal Z(x-y)u^p(y)\,\mathrm dy.
\end{aligned}
\] Therefore,
$0\leqslant v:=\mathcal{Z}*u^p\leqslant u$ almost everywhere in $\R^n$. 

For $\phi\in C_c^\infty(\R^n)$, we have
$|\mathcal L\phi(x)|\leqslant C_\phi(1+|x|)^{-n-2s}$, whence
\[
 \iint_{\R^n\times\R^n}\mathcal{Z}(x-y)u^p(y)|\mathcal L\phi(x)|\,dx\,dy
   =\int_{\R^n}v(x)|\mathcal L\phi(x)|\,dx<\infty.
\]
By the Fubini theorem and $\mathcal L_x\mathcal{Z}(x-y)=\delta_y$, we obtain
\[
 \int_{\R^n}v\,\mathcal L\phi\,dx
 =\int_{\R^n} u^p(y)
   \left(\int_{\R^n}\mathcal{Z}(x-y)\,\mathcal L\phi(x)\,dx\right)dy
 =\int_{\R^n}u^p(y)\phi(y)\,dy.
\]
Thus $\mathcal Lv=u^p$ in the distributional sense.

Set $h=u-v$. Then $h\in\mathcal L_s$, $h\geqslant0$ almost everywhere,
and $\mathcal{L}h=0$ in the distributional sense in $\R^n$.
By \cite[Corollary~1.3]{FW}, there exists $(a,c)\in\R^n\times\R$ such that
\[
 h(x)=a\cdot x+c \qquad\text{for a.e. }x\in\R^n.
\]
If $a\ne0$, the set $\{x:a\cdot x+c<0\}$ is a half-space of positive measure,
contradicting $h\geqslant0$ a.e. Thus $a=0$ and $c\geqslant0$.
If $c>0$, then $u=v+c\geqslant c$ almost everywhere. Lemma~\ref{lem:kernel} gives
\[
 v(x)=\int_{\R^n}\mathcal{Z}(x-y)u(y)^p\,dy
 \geqslant c^p\int_{|z|>1}\mathcal{Z}(z)\,dz
 \geqslant Cc^p\int_1^\infty r^{2s-1}\,dr=\infty,
\]
contrary to $v\leqslant u<\infty$ almost everywhere. Hence $c=0$ and
$u=\mathcal{Z}*u^p$ almost everywhere in $\R^n$.

Let $u\in C(\R^n)$ and fix $x_0$ with $v(x_0)<\infty$. For each $x\in\R^n$,
choose $x_k\to x$ with $u(x_k)=v(x_k)$. By
Lemma~\ref{lem:kernel}, uniformly in $k$,
\[
\begin{aligned}
 0\leqslant \mathcal{Z}(z)u(x_k-z)^p
 &\leqslant C \mathcal{Z}(z)\in L^1(B_1(0)),\\
 0\leqslant \mathbf1_{\{|x_k-y|\geqslant1\}}\mathcal{Z}(x_k-y)u(y)^p
 &\leqslant C \mathcal{Z}(x_0-y)u(y)^p\in L^1(\R^n).
\end{aligned}
\]
By the dominated convergence theorem,
\[
\begin{aligned}
 u(x)&=\lim_{k\to\infty}u(x_k)=\lim_{k\to\infty}\left[
 \int_{B_1(0)}\mathcal{Z}(z)u(x_k-z)^p\,dz
 +\int_{\R^n\setminus B_1(x_k)}\mathcal{Z}(x_k-y)u(y)^p\,dy\right]\\
 &=\int_{\R^n}\mathcal{Z}(x-y)u(y)^p\,dy .
\end{aligned}
\]

Conversely, if $u$ satisfies \eqref{sc:eq:representation},
arguing as above, we obtain $\mathcal Lu=u^p$ in the sense of distributions.
\end{proof}

\begin{lemma}\label{lem:ball-estimates}
Let $p>1$ and suppose that $u$ is a positive classical
solution of \eqref{eq:scalar}. Then there exists a
constant $C=C(n,s,p)>0$ such that
\[
 \int_{B_R(x_0)}u^p\,\dd x
 \leqslant CR^{n-\frac{2sp}{p-1}}
\]
for any $x_0\in\R^n$ and $R\geqslant1$.
\end{lemma}

\begin{proof}
For any $x_0\in\R^n$ and $R\geqslant1$, let
$
 A_R=\int_{B_R(x_0)}u^p\,\dd x.
$
By Lemma~\ref{lem:kernel} and
\eqref{sc:eq:representation}, for any $x\in B_R(x_0)$,
we have
\[
\begin{aligned}
 u(x)&\geqslant\int_{B_R(x_0)}
 \mathcal Z(x-y)u^p(y)\,\dd y\geqslant\frac{c}{R^{n-2s}}
 \int_{B_R(x_0)}u^p(y)\,\dd y
 =\frac{cA_R}{R^{n-2s}}.
\end{aligned}
\]
Hence, we obtain
$
 A_R\geqslant cR^{n-p(n-2s)}A_R^p.
$
Since $A_R>0$ and $p>1$, it follows that
$
 A_R\leqslant CR^{\frac{p(n-2s)-n}{p-1}}
 =CR^{n-\frac{2sp}{p-1}}.
$
\end{proof}

\subsection{A priori estimates}\label{sec:variational-lemmas}
We first establish the following regularity result for bounded
distributional solutions of $\mathcal Lw=f$ in $\R^n$.
\begin{lemma}\label{lem:regularity}
Let \(f\in L^\infty(\mathbb R^n)\) and let \(w\in L^\infty(\mathbb R^n)\) be a distributional solution of \(\mathcal Lw=f\) in \(\mathbb R^n\). Then \(w\in C^{1,\theta}(\mathbb R^n)\) for any \(\theta\in(0,1)\) and
\begin{equation}\label{eq:C1-estimate}
\|w\|_{C^{1,\theta}(\mathbb R^n)}
\leqslant C\bigl(\|w\|_\infty+\|f\|_\infty\bigr).
\end{equation}
Moreover, if \(f\) is Lipschitz continuous in \(\mathbb R^n\), then \(w\in C^{2,\theta}(\mathbb R^n)\) and
\begin{equation}\label{eq:C2-estimate}
\|w\|_{C^{2,\theta}}\leqslant C\left(
\|w\|_\infty+\|f\|_\infty+
\sup_{\substack{x,y\in\R^n\\x\ne y}}
\frac{|f(x)-f(y)|}{|x-y|}\right).
\end{equation}
where \(C>0\) depends only on \(n,s\) and \(\theta\).
\end{lemma}

\begin{proof}
We first regularize the equation as in \cite{SuXu}. 
Let $\rho_\varepsilon$ be a standard mollifier and set
$
w_\varepsilon=\rho_\varepsilon*w,
 f_\varepsilon=\rho_\varepsilon*f.
$
Then, we have that
\[
-\Delta w_\varepsilon+(-\Delta)^sw_\varepsilon=f_\varepsilon,
\qquad
\|w_\varepsilon\|_\infty\leqslant\|w\|_\infty,
\qquad
\|f_\varepsilon\|_\infty\leqslant\|f\|_\infty.
\]
Moreover, for any integer $k\geqslant1,$ $$\|D^k w_{\varepsilon}\|_{\infty}\leqslant\|D^k\rho_{\varepsilon}\|_{L^1(\R^n)}\|w\|_{\infty}<\infty.$$ The constants in the following estimates are independent of \(\varepsilon\).

Fix \(1<r<\infty\) and denote
$
\|g\|_{r,*}:=\sup_{x_0\in\mathbb R^n}
\|g\|_{L^r(B_1(x_0))}.
$
For any smooth bounded function \(z\) with bounded derivatives, the Taylor formula gives
\[
z(x+y)+z(x-y)-2z(x)
=\int_{-1}^1(1-|t|)y^TD^2z(x+ty)y\,dt.
\]
Then we have
\[
\begin{aligned}
&\|2z(x)-z(x+y)-z(x-y)\|_{r,*}\leqslant C\min\left\{
|y|^2\|D^2z\|_{r,*},\|z\|_\infty
\right\}.
\end{aligned}
\]
Using the Minkowski inequality, we obtain, for any \(0<\delta<1\),
\begin{equation}\label{eq:fractional-local-absorption}
\begin{aligned}
\sup_{x_0\in\R^n}\|(-\Delta)^sz\|_{L^r(B_1(x_0))}
&\leqslant c\delta^{2-2s}
\sup_{x_0\in\R^n}\|D^2z\|_{L^r(B_1(x_0))}
+c\delta^{-2s}\|z\|_\infty.
\end{aligned}
\end{equation}
Set
\[
A_\varepsilon:=\sup_{x_0\in\mathbb R^n}
\|w_\varepsilon\|_{W^{2,r}(B_1(x_0))}.
\]
Since $B_2(x_0)$ can be covered by $N=N(n)$ unit balls, we have
$
\sup_{x_0\in\R^n}\|g\|_{L^r(B_2(x_0))}
\leqslant C\|g\|_{r,*}.
$
Applying the interior $W^{2,r}$ estimate for the Laplacian
\cite{GT} to
\[
-\Delta w_\varepsilon
=f_\varepsilon-(-\Delta)^sw_\varepsilon
\quad\text{in }B_2(x_0)
\]
and using \eqref{eq:fractional-local-absorption}, we obtain
\[
\begin{aligned}
A_\varepsilon
&\leqslant C_r\bigl(
\|w\|_\infty+\|f\|_\infty+
\|(-\Delta)^sw_\varepsilon\|_{r,*}\bigr)\leqslant C_r\delta^{2-2s}A_\varepsilon
+C_{r,\delta}\bigl(\|w\|_\infty+\|f\|_\infty\bigr).
\end{aligned}
\]
Since \(s<1\), we may choose \(\delta>0\) sufficiently small such that
\[
C_r\delta^{2-2s}\leqslant\frac12.
\]
Noting that \(A_\varepsilon<\infty\) for each fixed \(\varepsilon>0\), we deduce that
\begin{equation}\label{eq:fractional-local}
\sup_{x_0\in\mathbb R^n}
\|w_\varepsilon\|_{W^{2,r}(B_1(x_0))}
\leqslant C_r\bigl(\|w\|_\infty+\|f\|_\infty\bigr).
\end{equation}
Given \(\theta\in(0,1)\), choose \(r>n/(1-\theta)\). By \eqref{eq:fractional-local} and the embedding theorem,
\[
\sup_{x_0\in\mathbb R^n}
\|w_\varepsilon\|_{C^{1,\theta}(\overline{B_{1/2}(x_0)})}
\leqslant C_\theta
\bigl(\|w\|_\infty+\|f\|_\infty\bigr).
\]
For \(|x-y|\geqslant1/2\), we have
\[
\frac{|\nabla w_\varepsilon(x)-\nabla w_\varepsilon(y)|}
{|x-y|^\theta}
\leqslant 2^{1+\theta}\|\nabla w_\varepsilon\|_\infty.
\]
Consequently,
\begin{equation}\label{eq:fractional-local-smooth}
\|w_\varepsilon\|_{C^{1,\theta}(\mathbb R^n)}
\leqslant C_\theta
\bigl(\|w\|_\infty+\|f\|_\infty\bigr).
\end{equation}
By the Arzelà–Ascoli theorem, up to a subsequence,
\[
w_\varepsilon\rightarrow w
\quad\text{in }C^1_{\mathrm{loc}}(\mathbb R^n),
\]
where we have used the fact that \(w_\varepsilon\to w\) in \(L^1_{\mathrm{loc}}(\mathbb R^n)\). Passing to the limit in the Hölder estimates for \(\nabla w_\varepsilon\), we obtain \eqref{eq:C1-estimate}.

Suppose now that \(f\) is Lipschitz continuous in \(\mathbb R^n\), arguing as in the proof of \eqref{eq:fractional-local-absorption}, we obtain
\begin{equation}\label{euq-lip}
\|(-\Delta)^sz\|_{C^\theta}
\leqslant C\delta^{2-2s}\|D^2z\|_{C^\theta}
+C\delta^{-2s}\|z\|_{C^\theta}.
\end{equation}
Applying the interior Schauder estimate \cite{GT} on \(B_2(x_0)\) and arguing as above for \(|x-y|\geqslant1/2\), we have
\[
\begin{aligned}
\|w_\varepsilon\|_{C^{2,\theta}}
\leqslant C_\theta\bigl(
&\|w_\varepsilon\|_\infty+
\|f_\varepsilon\|_{C^\theta}+\|(-\Delta)^sw_\varepsilon\|_{C^\theta}
\bigr).
\end{aligned}
\]
It follows from \eqref{euq-lip} that
\[
\begin{aligned}
\|w_\varepsilon\|_{C^{2,\theta}}
&\leqslant C_\theta\delta^{2-2s}
\|D^2w_\varepsilon\|_{C^\theta}+C_{\theta,\delta}\bigl(
\|w_\varepsilon\|_{C^\theta}
+\|f_\varepsilon\|_{C^\theta}\bigr).
\end{aligned}
\]
Choosing \(\delta>0\) sufficiently small and using \eqref{eq:fractional-local-smooth}, we deduce that
\[
\|w_\varepsilon\|_{C^{2,\theta}}
\leqslant C_\theta\bigl(
\|w\|_\infty+\|f\|_\infty+
\|f_\varepsilon\|_{C^\theta}\bigr).
\]
Moreover, since
\[
|f_\varepsilon(x)-f_\varepsilon(y)|
\leqslant\min\left\{
\operatorname{Lip}(f)|x-y|,2\|f\|_\infty
\right\},
\]
where $
\operatorname{Lip}(f)
:=\sup_{\substack{x,y\in\mathbb R^n\\x\ne y}}
\frac{|f(x)-f(y)|}{|x-y|},
$
we have
$
\|f_\varepsilon\|_{C^\theta}
\leqslant3\|f\|_\infty+\operatorname{Lip}(f).
$
Therefore,
\[
\|w_\varepsilon\|_{C^{2,\theta}(\mathbb R^n)}
\leqslant C_\theta\bigl(
\|w\|_\infty+\|f\|_\infty+
\operatorname{Lip}(f)\bigr).
\]
Passing to the limit along a further subsequence converging in \(C^2_{\mathrm{loc}}(\mathbb R^n)\), we obtain \eqref{eq:C2-estimate}.
\end{proof}

To prove Theorem~\ref{thm:supercritical} in the case
$p_s<p<p_1$, we consider the following dual variational problem. Set
$a=\frac{p+1}{p}$ and $m=\frac{p+1}{2}$.
Since
\[
\frac{n}{n-2s}<m<\frac{n}{n-2},
\]
it follows from Lemma~\ref{lem:kernel} that
$\mathcal Z\in L^m(\R^n)$.
For any $f\in L^a(\R^n)$, define
\[
\mathcal B(f):=\int_{\R^n}f(x)(\mathcal Z*f)(x)\,dx.
\]
Noting that
$\frac1m+\frac1a=1+\frac1{p+1}$ and $a'=p+1$,
by the H\"older and the Young inequality, we have
\[
|\mathcal B(f)|
\leqslant\|f\|_a\|\mathcal Z*f\|_{p+1}
\leqslant\|\mathcal Z\|_m\|f\|_a^2.
\]
We consider the following maximization problem
\begin{equation}\label{eq:maximum}
M:=\sup_{\|f\|_a=1}\mathcal B(f).
\end{equation}
Taking $f=|B_1|^{-\frac{1}{a}}\mathbf1_{B_1}$ and using
the positivity of $\mathcal Z$, we obtain
$0<M\leqslant\|\mathcal Z\|_m<\infty$.

\begin{lemma}\label{prop:attainment}
The supremum in \eqref{eq:maximum} is attained by a nonnegative
radially nonincreasing function.
\end{lemma}
\begin{proof}
For a measurable function $h$, let $h^*=(|h|)^*$, where $*$ is Schwarz rearrangement. Since $\mathcal Z=\mathcal Z^*$, the Riesz rearrangement inequality gives
\[
\mathcal B(f)\leqslant\mathcal B(|f|)\leqslant\mathcal B(f^*),
\qquad \norm{f^*}_a=\norm f_a;
\]
see \cite{Lieb,LL}. Thus there is a nonnegative, radial, nonincreasing maximizing sequence $f_k$ with $\|f_k\|_a=1$ and $\mathcal{B}(f_k)\to M$. After extraction,
\begin{equation}\label{eq:weak-limit}
f_k\rightharpoonup f\text{ in }L^a,
\qquad \norm f_a\leqslant1.
\end{equation}
Since the set of nonnegative, radially symmetric, and radially nonincreasing functions is closed and convex in \(L^r(\mathbb R^n)\) for \(1<r<\infty\), it is also weakly closed (see \cite{Brezis}). Consequently, by the weak convergence in \eqref{eq:weak-limit}, the limit function \(f\) is nonnegative, radially symmetric, and radially nonincreasing.

Next, we prove that
\[
\mathcal B(f_k)\longrightarrow \mathcal B(f).
\]
Fix $\varepsilon>0$. Since $\mathcal Z\in L^m(\mathbb R^n)$
and $C_c^\infty(\mathbb R^n)$ is dense in $L^m(\mathbb R^n)$,
there exist $K\in C_c^\infty(\mathbb R^n)$ and $T>0$ such that
\[
\|\mathcal Z-K\|_m<\varepsilon,
\qquad \supp K\subset B_T.
\]
Denote
\[
\mathcal B_K(h)=\int_{\mathbb R^n}h(K*h)\,dx,\qquad h\in L^a(\mathbb R^n).
\]
Applying the Young convolution inequality 
and using \eqref{eq:weak-limit}, we obtain
\begin{equation}\label{eq:kernel-approx}
\begin{aligned}
|\mathcal B(f_k)-\mathcal B_K(f_k)|
&\leqslant \|\mathcal Z-K\|_m\|f_k\|_a^2
\leqslant\varepsilon,\\
|\mathcal B(f)-\mathcal B_K(f)|
&\leqslant \|\mathcal Z-K\|_m\|f\|_a^2
\leqslant\varepsilon.
\end{aligned}
\end{equation}

Then we need to estimate $|\mathcal B_K(f_k)-\mathcal B_K(f)|$. We first consider the integrals over a fixed ball $B_R$.
Let $a'=p+1$ be the conjugate exponent of $a$. By the H\"older inequality, we have
\[
\|K*f_k\|_\infty\leqslant\|K\|_{a'},
\qquad
\|\nabla(K*f_k)\|_\infty\leqslant\|\nabla K\|_{a'}.
\]
Thus $\{K*f_k\}$ is uniformly bounded and equicontinuous
on $\overline{B_R}$. Moreover, for every $x\in\mathbb R^n$,
we have $K\in L^{a'}$. Hence
\eqref{eq:weak-limit} gives
\[
(K*f_k)(x)
=\int_{\mathbb R^n}K(x-y)f_k(y)\,\mathrm dy
\to
\int_{\mathbb R^n}K(x-y)f(y)\,\mathrm dy
=(K*f)(x).
\]
By the Arzel\`a--Ascoli theorem,
\[
K*f_k\to K*f
\quad\text{uniformly on }\overline{B_R}.
\]
Consequently, according to \eqref{eq:weak-limit} and $\mathbf1_{B_R}(K*f)\in L^{a'}$, we obtain
\begin{align}
\left|
\int_{B_R}f_k(K*f_k)\,dx-\int_{B_R}f(K*f)\,dx
\right|
&\leqslant |B_R|^{\frac{1}{a'}}
   \|K*f_k-K*f\|_{L^\infty(B_R)}
\notag\\
&\quad+
\left|\int_{B_R}(f_k-f)(K*f)\,dx\right|
\to0.
\label{eq:local-product}
\end{align}

We next estimate the integrals outside $B_R$. By the properties of $f_k$, we have
\begin{equation}\label{eq:radial-bound}
f_k(x)\leqslant|B_1|^{-\frac{1}{a}}|x|^{-\frac{n}{a}},\quad x\ne0.
\end{equation}

If $|x|>2T$ and $z\in B_T$, then
$|x-z|\geqslant\frac{|x|}{2}>T$. Hence \eqref{eq:radial-bound} yields
\[
|(K*f_k)(x)|
\leqslant\int_{B_T}|K(z)|f_k(x-z)\,\mathrm dz
\leqslant C\|K\|_1|x|^{-\frac{n}{a}}.
\]
Using \eqref{eq:radial-bound} together with
$\frac{2}{a}>1$, we obtain, for $R>2T$,
\begin{equation}\label{eq:radial-tail}
\int_{|x|>R}|f_k(K*f_k)|\,dx
\leqslant C_K\int_R^\infty r^{n-1-\frac{2n}{a}}\,\mathrm dr
\leqslant C_K'R^{n-\frac{2n}{a}}.
\end{equation}
This estimate is uniform in $k$ and also holds for
$f(K*f)$.

Therefore, by \eqref{eq:kernel-approx}, we have
\[
\begin{aligned}
|\mathcal B(f_k)-\mathcal B(f)|
&\leqslant2\varepsilon
+\left|\int_{B_R}f_k(K*f_k)\,dx-\int_{B_R}f(K*f)\,dx\right|\\
&\quad+\int_{|x|>R}|f_k(K*f_k)|\,dx
+\int_{|x|>R}|f(K*f)|\,dx.
\end{aligned}
\]
Passing to the upper limit as $k\to\infty$ and using
\eqref{eq:local-product} and \eqref{eq:radial-tail},
we obtain
\[
\limsup_{k\to\infty}
|\mathcal B(f_k)-\mathcal B(f)|
\leqslant2\varepsilon+2C_K'R^{n-\frac{2n}{a}}.
\]
For fixed $\varepsilon>0$ and the corresponding $K$,
letting first $R\to\infty$ and then $\varepsilon\to0$,
we obtain $\mathcal B(f_k)\to\mathcal B(f)$.
As $f_k$ is a maximizing sequence, we conclude that
\[
\mathcal B(f)=M.
\]

Finally, $M>0$ implies $\|f\|_a>0$.
By \eqref{eq:maximum}, and
\eqref{eq:weak-limit},
$
M=\mathcal B(f)
\leqslant M\|f\|_a^2
\leqslant M.
$
Thus $\|f\|_a=1$ and the supremum is attained.
\end{proof}

\begin{proposition}\label{prop:boundedness}
Let $p_s<p<p_1$. Every nonnegative $u\in L^{p+1}(\R^n)$ satisfying
$u=\mathcal Z*u^p$ almost everywhere belongs to $L^\infty(\R^n)$.
\end{proposition}
\begin{proof}
Set $\mathcal Z_0=\mathcal Z\mathbf1_{B_1}$ and
$\mathcal Z_\infty=\mathcal Z-\mathcal Z_0$.
Since $p>p_s$, Lemma~\ref{lem:kernel} gives
$\mathcal Z_\infty\in L^{p+1}(\R^n)$. Hence, by the H\"older inequality,
\begin{equation*}
 \|\mathcal Z_\infty*u^p\|_\infty
 \leqslant\|\mathcal Z_\infty\|_{p+1}\|u\|_{p+1}^p<\infty.
\end{equation*}
Let $H=\mathcal Z_0*u^p$. Then, for some $C>0$,
\begin{equation}\label{eq:split-ineq}
 0\leqslant u\leqslant H+C.
\end{equation}
Since $u\leqslant 2H$ on $\{u>2C\}$, splitting the integral over
$\{u\leqslant 2C\}$ and $\{u>2C\}$ gives, for any $p+1<q<\infty$,
\begin{equation}\label{eq:lift}
 \int_{\R^n}u^q\,\dd x
 \leqslant (2C)^{q-p-1}\int_{\R^n}u^{p+1}\,\dd x
 +2^q\int_{\R^n}H^q\,\dd x.
\end{equation}

Since $p<p_1$, we may choose $\frac{p+1}{2}<h<\frac{n}{n-2}$.
By Lemma~\ref{lem:kernel}, $\mathcal Z_0\in L^h(\R^n)$. Set
\begin{equation*}
 x_0=\frac1{p+1},\qquad x_{j+1}=px_j+\frac1h-1,\quad j\geqslant0.
\end{equation*}
It follows by induction that
\begin{equation*}
 x_j-x_{j+1}=p^j\left(\frac2{p+1}-\frac1h\right)>0.
\end{equation*}
Thus $x_j$ decreases to $-\infty$. Let $J\geqslant0$ be such that
$x_J>0\geqslant x_{J+1}$.

We claim that
\begin{equation}\label{eq:bootstrap-spaces}
 u\in L^{1/x_j}(\R^n),\qquad 0\leqslant j\leqslant J.
\end{equation}
This holds for $j=0$ by assumption. Suppose it holds for some $j<J$.
Since $px_j\leqslant \frac{p}{p+1}<1$ and $1+x_{j+1}=\frac{1}{h}+px_j$,
the Young inequality gives
\[
 \|H\|_{\frac{1}{x_{j+1}}}
 \leqslant\|\mathcal Z_0\|_h\|u^p\|_{\frac{1}{px_j}}
 =\|\mathcal Z_0\|_h\|u\|_{\frac{1}{x_j}}^p<\infty.
\]
As $\frac{1}{x_{j+1}}>p+1$, \eqref{eq:lift} yields
$u\in L^{\frac{1}{x_{j+1}}}(\R^n)$, proving \eqref{eq:bootstrap-spaces}.

Finally, $x_{J+1}\leqslant0$ implies
$
 0<px_J\leqslant1-\frac1h<\frac2n.
$
Thus $u^p\in L^r(\R^n)$ with $r=\frac{1}{px_J}>\frac{n}{2}$.
Since $r'=\frac{r}{r-1}<\frac{n}{n-2}$, Lemma~\ref{lem:kernel} and
the H\"older inequality give
$
 \|H\|_\infty\leqslant\|\mathcal Z_0\|_{r'}\|u^p\|_r<\infty.
$
The conclusion follows from \eqref{eq:split-ineq}.
\end{proof}

\section{Nonexistence of positive classical solutions}\label{sec:scalar-problem}
We write $d=n-2s$. To prove Theorem~\ref{thm:single-main} for $1<p<p_s$,
we rescale a positive classical solution $u$ of \eqref{eq:scalar} by setting
\[
 \alpha=\frac{2s}{p-1},\qquad v(x)=R^\alpha u(Rx),\qquad R\geqslant1.
\]
It suffices to show that $\int_{B_1}v^{p+1}\,dx$ is bounded independently of $R$.
Since we do not know a priori whether $v\in L^{p+1}(\R^n)$, we replace
$x\cdot\nabla v$ by $X\cdot\nabla v$, where $X$ has compact support.
Adapting the argument of Mei and Wei~\cite[Lemma~3.1 and Proposition~3.2]{MW}
to the mixed operator, we obtain the following localized Pohozaev identity.

\begin{lemma}\label{lem:localized-pohozaev}
Let $p>0$, $R\geqslant1$ and set
\[
\mathcal H(r)=R^d\mathcal Z(Rr),\qquad
J(r)=-r\mathcal H'(r),\quad r>0.
\]
Let $v\in C^1(\R^n)$ be a positive solution of
\[
v=\mathcal H*v^p\quad\text{in }\R^n.
\]
Then, for any $X\in C_c^1(\R^n;\R^n)$, we have
\begin{equation}\label{pohozaev}
\frac{2}{p+1}\int_{\R^n}(\operatorname{div}X)v^{p+1}\,dx
=\iint_{\R^{2n}}\Phi_X(x,y)J(|x-y|)
v^p(x)v^p(y)\,dx\,dy,
\end{equation}
where
\[
\Phi_X(x,y):=
\frac{(X(x)-X(y))\cdot(x-y)}{|x-y|^2},
\quad x\ne y.
\]
Moreover, the double integral is absolutely convergent.
\end{lemma}
\begin{proof}
Let $f=v^p$ and $\mathcal H(z)=\mathcal H(|z|)$ for $z\ne0$.
We first justify $\nabla v=(\nabla\mathcal H)*f$.
By Lemma~\ref{lem:kernel}, for fixed $R$,
\[
 \mathcal H(z)=O_R(|z|^{2-n}),\qquad
 |\nabla\mathcal H(z)|=O_R(|z|^{1-n})\quad\text{as }z\to0.
\]
Thus $$\int_{B_1}|\nabla\mathcal{H}(z)|dz\leqslant C_R\int_0^1r^{1-n}r^{n-1}dr<\infty.$$
For $|z|\geqslant1$, Lemma~\ref{lem:kernel} gives
$|\nabla\mathcal H(z)|\leqslant C\mathcal H(z)$. Therefore we obtain, for any $A>0$ and $x\in B_A$,
\begin{equation}\label{eq:localized-pohozaev-gradient}
\begin{aligned}
 \int_{\R^n}|\nabla\mathcal H(x-y)|f(y)\,\dd y
 &\leqslant \|f\|_{L^\infty(B_{A+1})}\int_{B_1}|\nabla\mathcal H(z)|\,\dd z+C\int_{\R^n}\mathcal{H}(x-y)f(y)dy\\
 &\leqslant C_{A,R}+Cv(x)<\infty,
 \end{aligned}
\end{equation}
which leads to $\nabla v=(\nabla\mathcal H)*f$ a.e. in $\R^n$.

Set
\[
 I=\int_{\R^n}f(x)X(x)\cdot\nabla v(x)\,\dd x.
\]
Since $X$ has compact support, estimate \eqref{eq:localized-pohozaev-gradient} gives
\[
 \iint_{\R^n\times\R^n}|X(x)|\,|\nabla\mathcal H(x-y)|f(x)f(y)\,\dd x\,\dd y
 <\infty.
\]
Therefore, $
I=\iint_{\mathbb R^n\times\mathbb R^n}
X(x)\cdot\nabla\mathcal H(x-y)\,f(x)f(y)\,dx\,dy.
$ Since $\nabla\mathcal H$ is odd, we also have $
I=-\iint_{\mathbb R^n\times\mathbb R^n}
X(y)\cdot\nabla\mathcal H(x-y)\,f(x)f(y)\,dx\,dy.$
Adding the two equations for
$I$ yields
\[
 2I=\iint_{\R^n\times\R^n}(X(x)-X(y))\cdot\nabla\mathcal H(x-y)
                  f(x)f(y)\,\dd x\,\dd y.
\]
For $x\ne y$, we have
\[
 \nabla\mathcal H(x-y)=-J(|x-y|)\frac{x-y}{|x-y|^2}.
\]
Consequently,
\[
 2I=-\iint_{\R^n\times\R^n}\Phi_X(x,y)J(|x-y|)f(x)f(y)\,\dd x\,\dd y.
\]
On the other hand, $f\nabla v=\frac{1}{p+1}\nabla(v^{p+1})$. Integrating by
parts and using the compact support of $X$, we obtain
\[
 2I=\frac{2}{p+1}\int_{\R^n}X\cdot\nabla(v^{p+1})\,\dd x
   =-\frac{2}{p+1}\int_{\R^n}(\operatorname{div}X)v^{p+1}\,\dd x.
\]
Therefore substituting $f=v^p$ proves \eqref{pohozaev}.
\end{proof}

To apply the localized Pohozaev identity in Lemma~\ref{lem:localized-pohozaev},
we need a lower bound for the term involving the radial derivative of the cut-off.
We obtain this bound by adapting the argument of Mei and Wei~\cite{MW}
to the mixed kernel $\mathcal H$.

For the rescaled solution $v$, set $f=v^p$. By Lemma~\ref{sc:lem:potential},
we have $v=\mathcal H*f$.
We now introduce the quantities needed to state Lemma~\ref{lem:directional-integral}.
For bounded $\varphi\geqslant0$ with compact support, write
\[
 E_\varphi(v):=\int_{\mathbb R^n}\varphi(x)v(x)^{p+1}\,dx.
\]
Define the measures
\[
 \begin{aligned}
 d\pi(x,y)&=\mathcal H(|x-y|)f(x)f(y)\,dx\,dy,\\
 d\mu(x,y)&=J(|x-y|)f(x)f(y)\,dx\,dy.
 \end{aligned}
\]
Let $\theta_x=\frac{x}{|x|}$ for $x\ne0$ and choose any $\theta_0\in\mathbb S^{n-1}$.
For $x\ne y$ and $e\in\mathbb S^{n-1}$, set
\[
 e_{xy}=\frac{x-y}{|x-y|},\qquad
 D_e(x,y)=(e\cdot e_{xy})^2,\qquad D(x,y)=D_{\theta_x}(x,y).
\]
Finally, let $m=n+3$ and fix an integer $N>n(m+1)+n+2$.
Choose a radial, nonincreasing cut-off $\eta\in C_c^2(\mathbb R^n)$ such that
\[
 \eta(x)=1\quad (|x|\leqslant1),\qquad
 \eta(x)=(2-|x|)_+^N\quad (|x|\geqslant 3/2),
\]
and set $w(x):=-x\cdot\nabla\eta(x)$. Then $w\geqslant0$ and $w=0$ outside $1<|x|<2$.

\begin{lemma}\label{lem:directional-integral}
For every $\varepsilon>0$ there exists $C_\varepsilon>0$ such that,
for all $R\geqslant1$,
\begin{equation}\label{sc:eq:pressure}
 \iint_{\mathbb R^{2n}} w(x)D(x,y)\,d\mu(x,y)
 \geqslant \frac{2}{p+1}E_w(v)-\varepsilon E_\eta(v)-C_\varepsilon .
\end{equation}
\end{lemma}

\begin{proof}
To obtain \eqref{sc:eq:pressure}, we average a fixed-direction estimate over spherical caps centered at \(\theta_x\), whose radii are chosen proportional to \(2-|x|\) near \(\partial B_2\).

All bounds are uniform in $R$. Lemma~\ref{lem:kernel} gives
$0\leqslant J\leqslant C\mathcal H$ and $\mathcal H(r)\leqslant Cr^{-d}$.
Hence $d\mu\leqslant C\,d\pi$ and, since $v=\mathcal H*f$,
\[
 \iint_{\mathbb R^{2n}}\varphi(x)\,d\pi(x,y)=E_\varphi(v).
\]
For $a\in\mathbb R^n$ and $L\geqslant1$, the change of variables
$y=Rx$ and Lemma~\ref{lem:ball-estimates} give
\[
 \int_{B_L(a)} f(x)\,dx
 =R^{\alpha p-n}\int_{B_{RL}(Ra)} u(y)^p\,dy
 \leqslant C L^{n-\alpha p}.
\]
In particular,  since \(f=v^p\) and \(p>1\), it follows from the H\"older inequality that $\int_{B_4}f+\int_{B_2}v\leqslant C$. For $0<\rho\leqslant1$, split the integral at radius one
and sum over the annuli $2^j<|x-y|\leqslant2^{j+1}$. Since
$n-d-\alpha p=-\alpha$, we obtain
\begin{equation}\label{app:eq:directional-tail}
 \int_{|x-y|>\rho}\mathcal H(|x-y|)f(y)\,dy
 \leqslant C\rho^{-d}+C\sum_{j=0}^\infty 2^{-j\alpha}
 \leqslant C\rho^{-d}.
\end{equation}

\medskip
\noindent\textit{Step 1. An inequality on two intervals.}
Fix $e\in\mathbb S^{n-1}$. Write $x=z+\sigma e$ and $y=z'+\tau e$
with $z,z'\in e^\perp$. 
For fixed $z\ne z'$, let
\[
 h=\sigma-\tau,\qquad r=(|z-z'|^2+h^2)^{1/2},\qquad
K(\sigma,\tau)
:=\mathcal H(|x-y|)
=\mathcal H(r).
\]
Then $D_e(x,y)=\frac{h^2}{r^2}$ and
$\partial_\sigma K=-\partial_\tau K=-\frac{hJ(r)}{r^2}$.

Let $I=(\sigma_-,\sigma_+)$ and $I'=(\tau_-,\tau_+)$ be bounded
intervals with midpoints $m_I,m_{I'}$. Denote $h_0=m_I-m_{I'}$ and
\[
 K_I(\tau)=\frac{K(\sigma_-,\tau)+K(\sigma_+,\tau)}{2},\qquad
 K_{I'}(\sigma)=\frac{K(\sigma,\tau_-)+K(\sigma,\tau_+)}{2}.
\]
For fixed $\tau$, integration by parts gives
\[
 \int_I(K-K_I)\,d\sigma
 =-\int_I(\sigma-m_I)\partial_\sigma K\,d\sigma.
\]
Integrating over $I'$ and adding the analogous identity with
$I$ and $I'$ interchanged, we obtain
\begin{equation}\label{app:eq:interval-identity}
 \begin{aligned}
 \iint_{I\times I'}(2K-K_I-K_{I'})
 &=-\iint_{I\times I'}
 \big[(\sigma-m_I)\partial_\sigma K+(\tau-m_{I'})\partial_\tau K\big]
 \\
 &=\iint_{I\times I'}\frac{(h-h_0)h}{r^2}J(r).
 \end{aligned}
\end{equation}
The overlap $L(h)=|I\cap(I'+h)|$ depends only on the distance
$|h-h_0|$ between the interval midpoints and is nonincreasing.
Thus $h_0[L(h)-L(-h)]\geqslant0$ for $h>0$. As $r$ is even in $h$
and $J\geqslant0$,
\[
 h_0\iint_{I\times I'}\frac{hJ(r)}{r^2}
 =\int_0^\infty\frac{hJ(r)}{r^2}\,h_0[L(h)-L(-h)]\,dh\geqslant0.
\]
Combining this estimate with \eqref{app:eq:interval-identity}, we obtain
\[
 \iint_{I\times I'}(2K-K_I-K_{I'})
 \leqslant \iint_{I\times I'}D_e J(r) .
\]
For $c_I,c_{I'}\geqslant0$, multiply by $\min\{c_I,c_{I'}\}$.
Using the nonnegativity of the endpoint averages and
$c_I+c_{I'}=2\min\{c_I,c_{I'}\}+|c_I-c_{I'}|$, we obtain
\begin{equation}\label{app:eq:interval}
 \begin{aligned}
 \iint_{I\times I'}(c_I+c_{I'})K
 &\leqslant\iint_{I\times I'}(c_I K_I+c_{I'} K_{I'})\\
 &\quad+\iint_{I\times I'}
 \big[\min\{c_I,c_{I'}\}D_eJ(r)+|c_I-c_{I'}|K\big] .
 \end{aligned}
\end{equation}
If $I$ is unbounded, we set $c_I=0$ and omit the term $c_IK_I$,
and similarly for $I'$. Then \eqref{app:eq:interval} follows
from $|c_I-c_{I'}|=c_I+c_{I'}$.

\medskip
\noindent\textit{Step 2. An estimate in a fixed direction.}
Fix $e\in\mathbb S^{n-1}$ and let $0\leqslant q\in C_c^1(\mathbb R^n)$.
Let $\Omega_t=\{f>t\}$ for $t>0$. For $x\in\Omega_t$, denote by
$I=I(e,x,t)$ the maximal interval in $\Omega_t\cap(x+\mathbb R e)$
containing $x$. Put
\[
 c_I=\inf_{\xi\in I}q(\xi),\qquad
 L_e(q)=\int_{\mathbb R^n}v(x)\int_0^{f(x)}(q(x)-c_I)\,dt\,dx.
\]
Then $0\leqslant L_e(q)\leqslant E_q(v)$. For $\tau\in\mathbb R$,
\[
 x+\tau e\in I\quad\Longleftrightarrow\quad
 \min_{0\leqslant\lambda\leqslant1}f(x+\lambda\tau e)>t.
\]
Taking $\tau\in\mathbb Q$ and using the continuity of $q$, we see that
the endpoints of $I$ and $c_I$ are measurable in $(e,x,t)$.

If $c_I>0$, then $I\subset\operatorname{supp}q$ is bounded and
$f(x_\pm)=t$ at its endpoints $x_\pm$. Since $v=\mathcal H*f$,
\[
 \frac12\int_{\mathbb R^n}
 \big[\mathcal H(|x_--y|)+\mathcal H(|x_+-y|)\big]f(y)\,dy
 =\frac{v(x_-)+v(x_+)}2=t^{1/p}.
\]

We sum \eqref{app:eq:interval} over all pairs of components $I,I'$ of
$\Omega_t\cap(z+\mathbb R e)$ and $\Omega_{t'}\cap(z'+\mathbb R e)$
and integrate in $z,z'\in e^\perp$ and $t,t'>0$.
Since $f=\int_0^\infty\mathbf 1_{\Omega_t}\,dt$, Tonelli's theorem
and symmetry give
\[
 2\int_{\mathbb R^n}\int_0^{f(x)}c_I v(x)\,dt\,dx
 \quad\text{and}\quad
 2\int_{\mathbb R^n}\int_0^{f(x)}c_I t^{1/p}\,dt\,dx
\]
for the left-hand side and the sum of the endpoint terms, respectively.
Both integrals are bounded by $2E_q(v)$. Since
$\min\{c_I,c_{I'}\}\leqslant q(x)$ and
\[
 |c_I-c_{I'}|\leqslant |q(x)-q(y)|+(q(x)-c_I)+(q(y)-c_{I'}),
\]
we obtain
\[
 \begin{aligned}
 &2\int_{\mathbb R^n}\int_0^{f(x)}
     c_I\big(v(x)-t^{1/p}\big)\,dt\,dx\\
 &\qquad\leqslant
 \iint_{\mathbb R^{2n}} q(x)D_e(x,y)\,d\mu(x,y)
 +\iint_{\mathbb R^{2n}} |q(x)-q(y)|\,d\pi(x,y)+2L_e(q),
 \end{aligned}
\]
where the terms involving $q(x)-c_I$ and $q(y)-c_{I'}$
each integrate to $L_e(q)$.

On the other hand, $f=v^p$ and $0\leqslant v(x)-t^{1/p}\leqslant v(x)$
for $0<t<f(x)$. Thus
\[
 \begin{aligned}
 \frac{2}{p+1}E_q(v)
 &=2\int_{\mathbb R^n}q(x)\int_0^{f(x)}
     \big(v(x)-t^{1/p}\big)\,dt\,dx\\
 &\leqslant 2\int_{\mathbb R^n}\int_0^{f(x)}
     c_I\big(v(x)-t^{1/p}\big)\,dt\,dx+2L_e(q).
 \end{aligned}
\]
It follows that
\begin{equation}\label{app:eq:fixed-direction}
 \frac{2}{p+1}E_q(v)
 \leqslant \iint_{\mathbb R^{2n}} q(x)D_e(x,y)\,d\mu(x,y)
 +\iint_{\mathbb R^{2n}} |q(x)-q(y)|\,d\pi(x,y)+4L_e(q).
\end{equation}

\medskip
\noindent\textit{Step 3. Averaging over spherical caps.}
Let $b(x)=\min\{1,(2-|x|)_+\}$. By the choice of $\eta$,
\[
 cb^N\leqslant\eta\leqslant Cb^N,\qquad
 0\leqslant w\leqslant Cb^{N-1},\qquad
 |\nabla w|\leqslant Cb^{N-2}.
\]
For $F\in L^1(\mathbb S^{n-1})$, let
$
 \langle F(e)\rangle=\frac{1}{|\mathbb S^{n-1}|}
 \int_{\mathbb S^{n-1}}F(e)\,dS(e).
$
Choose $0\leqslant\psi\in C^\infty([0,\infty))$ with $\psi=1$ near $0$
and $\psi=0$ on $[1,\infty)$. For $\omega\in\mathbb S^{n-1}$ and $0<a\leqslant1$, set
\[
 Z(a)=\left\langle\psi\left(\frac{|e-\omega|}{a}\right)\right\rangle.
\]
By rotation invariance, $Z(a)$ is independent of $\omega$.
Since the surface measure of $\{e\in\mathbb S^{n-1}:|e-\omega|<a\}$
is comparable to $a^{n-1}$, we have
\[
 ca^{n-1}\leqslant Z(a)\leqslant Ca^{n-1},\qquad
 |Z'(a)|\leqslant Ca^{n-2}.
\]
For $0<\kappa<1/4$, let
\[
 h_e(x)=
 \begin{cases}
 \displaystyle\frac{w(x)}{Z(\kappa b(x))}
 \psi\!\left(\frac{|e-\theta_x|}{\kappa b(x)}\right),&1<|x|<2,\\[2mm]
 0,&\text{otherwise}.
 \end{cases}
\]
For $1<|x|<2$, direct differentiation gives
\[
 |\nabla h_e|\leqslant C_\kappa\big(b^{1-n}|\nabla w|+b^{-n}w\big)
 \leqslant C_\kappa b^{N-n-1}.
\]
Since $w=|\nabla w|=0$ on $\partial B_1$ and $N-n>1$,
we have $h_e\in C_c^1(\mathbb R^n)$ and
\begin{equation}\label{app:eq:cap-weight}
 \langle h_e(x)\rangle=w(x),\qquad
 0\leqslant h_e\leqslant C_\kappa b^{N-n},\qquad
 |\nabla h_e|\leqslant C_\kappa b^{N-n-1}.
\end{equation}
If $h_e(x)>0$, then
$|D_e(x,y)-D(x,y)|\leqslant2|e-\theta_x|\leqslant2\kappa b(x)$.
Hence, by \eqref{app:eq:cap-weight},
\[
 \langle h_e(x)D_e(x,y)\rangle
 \leqslant w(x)D(x,y)+2\kappa b(x)w(x)
 \leqslant w(x)D(x,y)+C\kappa\eta(x).
\]
Since $d\mu\leqslant C\,d\pi$, integration yields
\begin{equation}\label{app:eq:cap-direction}
 \left\langle\iint_{\mathbb R^{2n}} h_e(x)D_e(x,y)\,d\mu(x,y)\right\rangle
 \leqslant \iint_{\mathbb R^{2n}} w(x)D(x,y)\,d\mu(x,y)+C\kappa E_\eta(v).
\end{equation}

\medskip
\noindent\textit{Step 4. Estimates of the error terms.}
In \eqref{app:eq:fixed-direction} we take $q=h_e$.
Fix $0<\delta<1/4$ and put $\ell(x)=\delta b(x)^m$.
If $x\in B_2$ and $|x-y|\leqslant\ell(x)$, then
$b(\xi)\leqslant b(x)+\ell(x)\leqslant2b(x)$ for $\xi\in[x,y]$.
By \eqref{app:eq:cap-weight} and $m=n+3$,
\[
 \begin{aligned}
 |h_e(x)-h_e(y)|
 &\leqslant \ell(x)\sup_{\xi\in[x,y]}|\nabla h_e(\xi)|\leqslant C_\kappa\delta b(x)^{N-n-1+m}
 \leqslant C_\kappa\delta\eta(x).
 \end{aligned}
\]
For $b(y)\leqslant b(x)$ we also have
$|h_e(x)-h_e(y)|\leqslant C_\kappa b(x)^{N-n}$.
By symmetry and \eqref{app:eq:directional-tail} with $\rho=\ell(x)$, we obtain
\begin{equation}\label{app:eq:cap-difference}
 \begin{aligned}
 &\iint_{\mathbb R^{2n}}|h_e(x)-h_e(y)|\,d\pi(x,y)\\
 &\leqslant C_\kappa\delta E_\eta(v)+C_\kappa\int_{B_2}b(x)^{N-n}f(x)
 \int_{|x-y|>\ell(x)}\mathcal H(|x-y|)f(y)\,dy\,dx\\
 &\quad\leqslant C_\kappa\delta E_\eta(v)+C_{\kappa,\delta}
 \int_{B_2} b(x)^{N-n-md}f(x)\,dx\leqslant C_\kappa\delta E_\eta(v)+C_{\kappa,\delta},
 \end{aligned}
\end{equation}
where we used $N-n-md>0$ and $\int_{B_2}f(x)\,dx\leqslant C$.

Let $w(x)>0$, $0<t<f(x)$ and write $\ell=\ell(x)$,
$I=I(e,x,t)$ and $c_I=\inf_I h_e$.
If $|I|\leqslant\ell$, the above estimate on $\overline{B_\ell(x)}$ gives
\[
 0\leqslant h_e(x)-c_I\leqslant C_\kappa\delta\eta(x).
\]
If $|I|>\ell$, then either $x+re\in I$ for all $0<r<\ell/2$
or $x-re\in I$ for all $0<r<\ell/2$. Hence
\[
 \mathbf 1_{\{|I|>\ell\}}\leqslant
 \frac{C}{\ell^n}\int_0^{\ell/2}
 \big[\mathbf 1_{\Omega_t}(x+re)+\mathbf 1_{\Omega_t}(x-re)\big]
 r^{n-1}\,dr.
\]
Averaging over $e\in\mathbb S^{n-1}$ and using polar coordinates, we obtain
\[
 \begin{aligned}
 \int_0^{f(x)}\big\langle\mathbf 1_{\{|I|>\ell\}}\big\rangle\,dt
 &\leqslant C\ell^{-n}\int_{B_{\ell/2}(x)}\int_0^{f(x)}
 \mathbf 1_{\Omega_t}(y)\,dt\,dy\\
 &=C\ell^{-n}\int_{B_{\ell/2}(x)}\min\{f(x),f(y)\}\,dy\leqslant C\ell^{-n}\int_{B_4}f(y)\,dy\leqslant C\ell^{-n}.
 \end{aligned}
\]
It follows from \eqref{app:eq:cap-weight} and $N>n(m+1)$ that
\[
 \begin{aligned}
 \int_0^{f(x)}\langle h_e(x)-c_I\rangle\,dt
 &\leqslant C_\kappa\delta\eta(x)f(x)+C_\kappa b(x)^{N-n}\ell^{-n}\\
 &= C_\kappa\delta\eta(x)f(x)+C_\kappa\delta^{-n}b(x)^{N-n-mn}\leqslant C_\kappa\delta\eta(x)f(x)+C_{\kappa,\delta}.
 \end{aligned}
\]
Since $h_e(x)=c_I=0$ whenever $w(x)=0$, we have
\begin{equation}\label{app:eq:loss}
 \begin{aligned}
 \langle L_e(h_e)\rangle
 &=\int_{B_2}v(x)\int_0^{f(x)}\langle h_e(x)-c_I\rangle\,dt\,dx\\
 &\leqslant C_\kappa\delta E_\eta(v)+C_{\kappa,\delta}\int_{B_2}v(x)\,dx\leqslant C_\kappa\delta E_\eta(v)+C_{\kappa,\delta}.
 \end{aligned}
\end{equation}

Averaging \eqref{app:eq:fixed-direction} with $q=h_e$ and using
\eqref{app:eq:cap-weight}--\eqref{app:eq:loss}, we conclude that
\[
 \begin{aligned}
 \frac{2}{p+1}E_w(v)
 &=\frac{2}{p+1}\langle E_{h_e}(v)\rangle\\
 &\leqslant \iint_{\mathbb R^{2n}} w(x)D(x,y)\,d\mu(x,y)
 +(C\kappa+C_\kappa\delta)E_\eta(v)+C_{\kappa,\delta}.
 \end{aligned}
\]
Choosing first $\kappa$ and then $\delta$, independently of $R$, so that
$C\kappa\leqslant\varepsilon/2$ and $C_\kappa\delta\leqslant\varepsilon/2$,
we obtain \eqref{sc:eq:pressure}.
\end{proof}

\subsection{Below the threshold: \texorpdfstring{$0<p<p_s$}{0 < p < pₛ}}\label{scalar:nonexistence}

For $0<p\leqslant1$, a minimum argument on large balls suffices.
For $1<p<p_s$, the difficulty in applying Lemma~\ref{lem:localized-pohozaev}
is that $J\not\equiv d\mathcal H$. We show that the Fourier transform
of $d\mathcal H-J$ is nonnegative and use Lemma~\ref{lem:directional-integral}
to cancel the terms involving $E_w(v)$.

\begin{proof}[Proof of Theorem~\ref{thm:single-main}]
Suppose that $u$ is a positive classical solution of \eqref{eq:scalar} for some $0<p<p_s$.

\smallskip\noindent
\textbf{\boldmath Case 1: $0<p\pmb{\leqslant}1$.}
Fix $R\geqslant1$.
Since $u$ is positive and continuous, it attains its minimum
$m_R=\min\limits_{\overline B_R}u>0$ at some $x_R\in\overline B_R$.
For $y\in B_R\setminus\{x_R\}$ we have $|x_R-y|\leqslant2R$.
By Lemma~\ref{lem:kernel}, we have
$\mathcal{Z}(x_R-y)\geqslant \mathcal{Z}(2R)\geqslant cR^{2s-n}$.
Therefore, Lemma~\ref{sc:lem:potential} gives
\[
\begin{aligned}
 m_R=u(x_R)
 &=\int_{\R^n}\mathcal{Z}(x_R-y)u(y)^p\,dy\geqslant\int_{B_R}\mathcal{Z}(x_R-y)u(y)^p\,dy
 \geqslant C R^{2s}m_R^p.
\end{aligned}
\]
 The constant $C>0$ is independent of $R$.
Since $0\in B_R$, we have $m_R\leqslant u(0)$. Dividing by $m_R^p$ and using $1-p\geqslant0$, we obtain
\[
 C R^{2s}\leqslant m_R^{1-p}\leqslant u(0)^{1-p}.
\]
The right-hand side is independent of $R$.
Letting $R\to\infty$ gives a contradiction since $s>0$.

\smallskip\noindent
\textbf{\boldmath Case 2: $1<p<p_s$.}
For $R\geqslant1$, since $u>0$, we have
\[
 0<\int_{B_1}u^{p+1}\dd x\leqslant\int_{B_R}u^{p+1}\dd x .
\]
To contradict this lower bound as $R\to\infty$, it suffices to prove
\begin{equation}\label{sc:eq:subcritical-decay}
 \int_{B_R}u^{p+1}\dd x\leqslant C R^{-\gamma},
 \qquad \gamma=\frac{(n-2s)(p_s-p)}{p-1}>0,
\end{equation}
for all $R\geqslant1$, with $C$ independent of $R$.

We return to the rescaling introduced at the beginning of this section.
Since $\alpha p=\alpha+2s$, the rescaled solution $v$ satisfies
\[
 -a_R\Delta v+(-\Delta)^s v=v^p\quad\text{in }\R^n,\qquad a_R=R^{2s-2}.
\]
Changing variables $y=Rx$ gives
\begin{equation}\label{sc:eq:rescaled-solution}
 \int_{B_1}v^{p+1}\dd x
 =R^{\alpha(p+1)-n}\int_{B_R}u^{p+1}\dd y
 =R^\gamma\int_{B_R}u^{p+1}\dd y.
\end{equation}
Thus \eqref{sc:eq:subcritical-decay} is equivalent to
\begin{equation}\label{equv}
 \int_{B_1}v^{p+1}\dd x\leqslant C,
\end{equation}
with $C$ independent of $R\geqslant1$.

The kernel $\mathcal H$ obtained by rescaling \eqref{sc:eq:representation}
has Fourier transform
\[
 \widehat{\mathcal H}(\xi)=R^{-2s}\widehat{\mathcal Z}(\xi/R)
 =\frac{1}{a_R|\xi|^2+|\xi|^{2s}}.
\]
By Lemma~\ref{lem:kernel}, $\mathcal H$ is positive and radially
nonincreasing. And, for $R\geqslant1$ and $r>0$, we have
\begin{gather}
 0\leqslant-r\mathcal{H}'(r)=-rR^{d+1}\mathcal{Z}'(Rr)\leqslant C\mathcal{H}(r),
 \label{eq:rescaled-kernel-derivative}\\
 c\,r^{-d}\min\{1,(Rr)^{2-2s}\}\leqslant\mathcal{H}(r)
 \leqslant C\,r^{-d}\min\{1,(Rr)^{2-2s}\},
 \label{eq:rescaled-kernel-size}
\end{gather}
where the constants $c,C>0$ depend only on $n$ and $s$.

By Lemma \ref{lem:ball-estimates}, for $z\in\R^n$ and $L\geqslant1$, we have 
\begin{equation} \label{scal-first}
    \int_{B_L(z)}v^p(y)dy=R^{\alpha p-n}\int_{B_{RL}(Rz)}u^p(y)dy\leqslant CR^{\alpha p-n}(RL)^{n-\alpha p}=CL^{n-\alpha p}.
\end{equation}
Next, we claim that, for every $x\in B_2$ and $0<t\leqslant1$, we have
\begin{equation*}\label{con}
\int_{|x-y|>t}\mathcal{H}(|x-y|)f(y)\dd y\leqslant Ct^{-d}.
\end{equation*}
Indeed, \eqref{eq:rescaled-kernel-size} and \eqref{scal-first} give
\begin{equation}\label{one}
\int_{t<|x-y|\leqslant1}\mathcal{H}(|x-y|)f(y)\dd y\leqslant Ct^{-d}\int_{B_1(x)}f(y)dy \leqslant Ct^{-d}.\end{equation}
For $2^j<|x-y|\leqslant2^{j+1}$, $j\geqslant0$, we obtain
\begin{equation}\label{two}
\int_{2^j<|x-y|\leqslant 2^{j+1}}\mathcal{H}(|x-y|)f(y)\dd y\leqslant C2^{-jd}\int_{B_{2^{j+1}}(x)}f(y)dy\leqslant C2^{-\alpha j}.
\end{equation}
Combining \eqref{one} with \eqref{two}, we deduce
\begin{equation}\label{sc:eq:tail}
\begin{aligned}
\int_{|x-y|>t}\mathcal{H}(|x-y|)f(y)\dd y
\leqslant C\left(t^{-d}+\sum_{j\geqslant0}2^{-j\alpha}\right)
\leqslant Ct^{-d},
\end{aligned}
\end{equation}
where the constants $C$ depend only on $n,s,p$.

Since $\eta=1$ in $B_1$, it suffices to bound $E_\eta(v)$ uniformly in $R$
to obtain \eqref{equv}. For this purpose, set $G(r)=d\mathcal H(r)-J(r)$.
By \eqref{eq:rescaled-kernel-derivative}, $0\leqslant J\leqslant C\mathcal H$
and $|G|\leqslant C\mathcal H$.
Since $G=d\mathcal H+x\cdot\nabla\mathcal H$, we have
\begin{equation}\label{sc:eq:multiplier}
 \widehat G(\xi)=\frac{(2-2s)a_R|\xi|^2}
 {(a_R|\xi|^2+|\xi|^{2s})^2}=(2-2s)a_R|\xi|^2\widehat{\mathcal{H}}^2(\xi).
\end{equation}

For any real-valued $g\in C_c^\infty(\mathbb R^n)$,
let $\widetilde g(x)=g(-x)$. Then
\[
\begin{aligned}
\int_{\mathbb R^n}g(G*g)\,dx
&=\langle G,g*\widetilde g\rangle=\frac{1}{(2\pi)^n}
\int_{\mathbb R^n}\widehat G(\xi)
|\widehat g(\xi)|^2\,d\xi.
\end{aligned}
\]
Since $n+2>4s$, we have
$i\xi\widehat{\mathcal H}\widehat g\in L^2(\mathbb R^n)$.
It follows from \eqref{sc:eq:multiplier} and the Plancherel identity that
\begin{equation}\label{sc:eq:positive-form}
 Q(g):=\int_{\R^n}g(G*g)\dd x
 = (2-2s)a_R\int_{\R^n}|\nabla(\mathcal{H}*g)|^2\dd x\geqslant0 .
\end{equation}
By approximation, \eqref{sc:eq:positive-form} also holds for any
bounded, compactly supported real-valued function $g$.
Indeed, choose $M>0$ such that $\operatorname{supp}g\subset B_M$
and take a sequence of real-valued functions
$g_k\in C_c^\infty(B_M)$ such that
$
g_k\longrightarrow g\quad\text{in }L^2(\R^n).
$
Since $G,\mathcal H\in L^1_{\mathrm{loc}}(\R^n)$,
the Young inequality gives
\[
Q(g_k)\longrightarrow Q(g),\qquad
\mathcal H*g_k\longrightarrow\mathcal H*g
\quad\text{in }L^2_{\mathrm{loc}}(\R^n).
\]
On the other hand, applying \eqref{sc:eq:positive-form}
to $g_j-g_k$, we obtain
\[
\begin{aligned}
&(2-2s)a_R\|\nabla(\mathcal H*(g_j-g_k))\|_2^2=Q(g_j-g_k)\leqslant \|G\|_{L^1(B_{2M})}\|g_j-g_k\|_2^2
\rightarrow0
\end{aligned}
\]
as $j,k\to\infty$.
Thus, we have
\[
\nabla(\mathcal H*g_k)\rightarrow\nabla(\mathcal H*g)
\quad\text{in }L^2(\R^n).
\]
Passing to the limit in \eqref{sc:eq:positive-form} with $g_k$
in place of $g$ gives the desired conclusion.

We use the bounds for $\mu$ and $\pi$ and the function $b$ from the
proof of Lemma~\ref{lem:directional-integral}. The choice of $\eta$ gives
\begin{equation}\label{sc:eq:radial-cutoff}
cb^N\leqslant\eta\leqslant Cb^N,\qquad
|\nabla\eta|\leqslant Cb^{N-1},\qquad
|D^2\eta|\leqslant Cb^{N-2}.
\end{equation}
Set $X(x)=x\eta(x)$.
Since $\operatorname{div}X=n\eta-w$,
Lemma~\ref{lem:localized-pohozaev} gives
\begin{equation}\label{sc:eq:virial}
\frac{2}{p+1}\big(nE_\eta(v)-E_w(v)\big)
=\iint_{\R^{2n}}\Phi(x,y)\dd\mu,
\end{equation}
where $\Phi=\Phi_X$. Since $\eta$ is radial,
\[
e_{xy}\cdot DX(x)e_{xy}
=\eta(x)-w(x)D(x,y).
\]
Let
\[
F(x,y)=|\Phi(x,y)-\eta(x)+w(x)D(x,y)|
       +|\eta(x)-\eta(y)|.
\]
We claim that for any $\varepsilon>0$,
\begin{equation}\label{sc:eq:localization}
\iint_{\R^{2n}}F(x,y)\dd\pi
\leqslant\varepsilon E_\eta(v)+C_\varepsilon,
\end{equation}
where $C_\varepsilon$ is independent of $R$.

Indeed, let $r=|x-y|$, $\beta=\max\{b(x),b(y)\}$
and fix $0<\delta<1/4$.
Since $F=0$ whenever $\beta=0$, we need only consider
the following two regions
\[
A_\delta=\{\beta>0,\ 0<r\leqslant\delta\beta^m\},
\qquad
B_\delta=\{\beta>0,\ r>\delta\beta^m\}.
\]

For $(x,y)\in A_\delta$, we have
$b(z)\leqslant\beta+r\leqslant2\beta$
for any $z\in[x,y]$. By the Taylor formula and
\eqref{sc:eq:radial-cutoff},
\[
\begin{aligned}
F(x,y)
&\leqslant Cr\sup_{z\in[x,y]}
\bigl(|D^2X(z)|+|\nabla\eta(z)|\bigr)\leqslant Cr\beta^{N-2}
\leqslant C\delta\beta^N\leqslant C\delta(\eta(x)+\eta(y)).
\end{aligned}
\]
Thus, 
\[
\iint_{A_\delta}F\dd\pi
\leqslant C\delta\int_{\R^n}\eta f(\mathcal H*f)\dd x
=C\delta E_\eta(v).
\]

For $(x,y)\in B_\delta$, it follows from the definition
of $\Phi$ and \eqref{sc:eq:radial-cutoff} that
\[
\begin{aligned}
F(x,y)
&\leqslant C\left(\frac{\beta^N}{r}+\beta^{N-1}\right)\leqslant\frac C\delta
\bigl(b(x)^{N-m}+b(y)^{N-m}\bigr).
\end{aligned}
\]
Since $r>\delta\beta^m\geqslant\delta b(x)^m$,
it follows from \eqref{sc:eq:tail}
with $t=\delta b(x)^m$ that
\[
\begin{aligned}
\iint_{B_\delta}F\dd\pi
&\leqslant\frac C\delta
\int_{B_2}b(x)^{N-m}f(x)
\int_{|x-y|>\delta b(x)^m}
\mathcal H(|x-y|)f(y)\dd y\dd x\\
&\leqslant C\delta^{-d-1}
\int_{B_2}b(x)^{N-m(d+1)}f(x)\dd x\leqslant C\delta^{-d-1},
\end{aligned}
\]
where the last inequality follows from $N>m(d+1)$
and \eqref{scal-first}. Combining the above estimates and choosing $\delta$
sufficiently small, we obtain \eqref{sc:eq:localization}.

Since $\dd\mu\leqslant C\dd\pi$, it follows from
\eqref{sc:eq:virial} and \eqref{sc:eq:localization} that
\[
\begin{aligned}
\frac{2}{p+1}(nE_\eta(v)-E_w(v))
&\leqslant\iint_{\R^{2n}}\eta(x)\dd\mu
-\iint_{\R^{2n}}w(x)D(x,y)\dd\mu+\varepsilon E_\eta(v)+C_\varepsilon.
\end{aligned}
\]
We first estimate the term involving $\eta$. Since $J=d\mathcal H-G$ and $\mathcal H*f=v$, we have
\[
\iint_{\R^{2n}}\eta(x)\dd\mu=dE_\eta(v)-I_\eta,
\]
where
\[
I_\eta:=\iint_{\R^{2n}}
\eta(x)G(|x-y|)f(x)f(y)\dd x\dd y.
\]
Let $g=\sqrt{\eta}\,f$, we obtain
\begin{equation}\label{eq:cutoff-symmetrization}
\begin{aligned}
I_\eta
&=Q(g)+\frac12\iint_{\R^{2n}}
G(|x-y|)f(x)f(y)
\bigl(\sqrt{\eta(x)}-\sqrt{\eta(y)}\bigr)^2
\dd x\dd y.
\end{aligned}
\end{equation}
All the integrals in \eqref{eq:cutoff-symmetrization}
are absolutely convergent, since $|G|\leqslant C\mathcal H$
and
\begin{gather}
\iint_{\R^{2n}}\eta(x)\dd\pi
=\int_{\R^n}\eta v^{p+1}\dd x
=E_\eta(v),\label{eq:cutoff-mass}\\
\iint_{\R^{2n}}(\eta(x)+\eta(y))\dd\pi
=2E_\eta(v)<\infty.\label{eq:cutoff-mass-sum}
\end{gather}

Noting that $(\sqrt a-\sqrt b)^2\leqslant |a-b|$
for any $a,b\geqslant0$, we deduce from
\eqref{sc:eq:positive-form} and \eqref{sc:eq:localization}
that
\begin{equation*}
\begin{aligned}
I_\eta
&\geqslant Q(g)-C\iint_{\R^{2n}}
|\eta(x)-\eta(y)|\dd\pi\geqslant-\varepsilon E_\eta(v)-C_\varepsilon.
\end{aligned}
\end{equation*}
Consequently,
\begin{equation}\label{sc:eq:defect}
\iint_{\R^{2n}}\eta(x)\dd\mu
\leqslant(d+\varepsilon)E_\eta(v)+C_\varepsilon.
\end{equation}

To estimate the term involving $w(x)D(x,y)$,
we need Lemma~\ref{lem:directional-integral}.

Combining \eqref{sc:eq:defect} and
\eqref{sc:eq:pressure} with the estimate obtained from
\eqref{sc:eq:virial} and \eqref{sc:eq:localization},
we have
\[
\frac{2}{p+1}(nE_\eta(v)-E_w(v))
\leqslant (d+3\varepsilon)E_\eta(v)
-\frac{2}{p+1}E_w(v)+C_\varepsilon.
\]
Consequently,
\[
\left(\frac{2n}{p+1}-d-3\varepsilon\right)E_\eta(v)
\leqslant C_\varepsilon.
\]
Since $p<p_s$, we have
\[
\frac{2n}{p+1}-d
=\frac{d(p_s-p)}{p+1}>0.
\]
Choosing $\varepsilon>0$ sufficiently small, we obtain
$E_\eta(v)\leqslant C$, where $C$ is independent of $R$.

Recalling \eqref{sc:eq:rescaled-solution} and noting that
$\eta=1$ in $B_1$, we deduce that
\[
\begin{aligned}
0<\int_{B_1}u^{p+1}\dd x
\leqslant\int_{B_R}u^{p+1}\dd x=R^{-\gamma}\int_{B_1}v^{p+1}\dd x\leqslant R^{-\gamma}E_\eta(v)
\leqslant CR^{-\gamma}.
\end{aligned}
\]
Letting $R\to\infty$ gives a contradiction since $\gamma>0$.
This completes the proof.
\end{proof}

\subsection{At the threshold: \texorpdfstring{$p=p_s$}{p=pₛ}}\label{scalar:critical}

Since $2n/(p_s+1)=d$, the preceding argument gives no uniform bound
for $E_\eta(v)$. We prove Theorem~\ref{thm:single-critical} by the method
of moving spheres. The difficulty is that equation~\eqref{eq:scalar}
is not invariant under the Kelvin transform.
For $0<s<\frac12$, we move spheres of the same radius about all centers
simultaneously. The comparison is then equivalent to a two-point inequality
for $\log u$ (Proposition~\ref{prop:critical-small-s}).
For $\frac12\leqslant s<1$, a comparison of the dilations of $\mathcal Z$
yields a strictly positive integral term, which allows us to move the
spheres further (Proposition~\ref{prop:critical-unrestricted}).

\begin{proposition}\label{prop:critical-small-s}
If $p=p_s$ and $0<s<\frac12$, equation~\eqref{eq:scalar}
has no positive classical solution.
\end{proposition}

\begin{proof}
Suppose that $u$ is a positive classical solution of \eqref{eq:scalar}.
Set $d=n-2s$, $q=n+2s$ and $h=\log u$.

We first prove that $u$ is bounded. Since $n-\frac{2sp}{p-1}=\frac d2$,
Lemmas~\ref{lem:kernel} and~\ref{lem:ball-estimates} give
\[
 \int_{\R^n\setminus B_1(x)}\mathcal Z(x-y)u^p(y)\dd y
 \leqslant C\sum_{j\geqslant0}2^{-jd}\int_{B_{2^{j+1}}(x)}u^p\dd y
 \leqslant C\sum_{j\geqslant0}2^{-jd/2}\leqslant C.
\]
Thus $u\leqslant\mathcal Z_0*u^p+C$ by Lemma~\ref{sc:lem:potential},
where $\mathcal Z_0=\mathcal Z\mathbf1_{B_1}$.
As $s<\frac12$, we may take $p<r<\frac{n}{n-2}$, so that
$\mathcal Z_0\in L^r(\R^n)$. Let $A_t=\sup_x\|u\|_{L^t(B_1(x))}$.
By Lemma~\ref{lem:ball-estimates}, $A_p<\infty$.
Set $q_0=p$ and, for $\frac{p}{q_j}+\frac1r>1$, let
$\frac{1}{q_{j+1}}=\frac{p}{q_j}+\frac{1}{r}-1$. By the Young inequality and a finite
covering of $B_2(x)$ by unit balls, we have
\[
 \|u\|_{L^{q_{j+1}}(B_1(x))}
 \leqslant C+\|\mathcal Z_0\|_r\|u\|_{L^{q_j}(B_2(x))}^p
 \leqslant C(1+A_{q_j}^p).
\]
Since $\frac{1}{q_j}-\frac{1}{q_{j+1}}=p^j(\frac1p-\frac1r)$, we reach
$\frac {p}{q_j}+\frac1r\leqslant1$ in finitely many steps.
Since $(q_j/p)'\leqslant r$, we have
$\mathcal Z_0\in L^r(B_1)\subset L^{(q_j/p)'}(B_1)$.
Hence, by the H\"older inequality,
$\|u\|_\infty\leqslant C+
 \|\mathcal Z_0\|_{(q_j/p)'}A_{q_j}^p<\infty.$

We claim that for $x,y\in\R^n$ and $L\geqslant1$,
\begin{equation}\label{eq:crit-ratio}
 u(y)\leqslant C(1+|x-y|)^du(x),\qquad
 |\nabla h(x)|\leqslant C_Lu^{p-1}(x)+\frac CL.
\end{equation}
For fixed $x$, $
F(y)=\frac{u(y)}{(1+|x-y|)^d}
$ vanishes at infinity.
Let $F(z)=\max F$. Then
\begin{equation}\label{eq:crit-near-max}
 u(y)\leqslant2^du(z),\qquad y\in B_1(z).
\end{equation}
For $0<\varepsilon<1$, \eqref{eq:crit-near-max} gives
$u^p\leqslant Cu(z)$ in $B_\varepsilon(z)$.
On $\R^n\setminus B_{\varepsilon}(z)$, Lemma~\ref{lem:kernel} gives
$\mathcal Z(z-y)\leqslant C_\varepsilon(1+|x-z|)^d\mathcal Z(x-y)$.
Using
$\int_{B_\varepsilon}\mathcal Z\dd y\leqslant C\varepsilon^2$, we get
\begin{equation}\label{eq:crit-split-at-z}
 u(z)\leqslant C\varepsilon^2u(z)+C_\varepsilon(1+|x-z|)^du(x).
\end{equation}
Taking $C\varepsilon^2\leqslant\frac12$ in \eqref{eq:crit-split-at-z}
yields $F(y)\leqslant F(z)\leqslant Cu(x)$.
As in the proof of Lemma~\ref{lem:localized-pohozaev},
$\nabla u=(\nabla\mathcal Z)*u^p$ a.e.
Since $u\leqslant C_Lu(x)$ in $B_L(x)$, $\nabla\mathcal Z\in L^1(B_L)$
and $|\nabla\mathcal Z|\leqslant \frac C L\mathcal Z$ outside $B_L$,
we have $|\nabla u|\leqslant C_Lu^p+\frac C L u$. This proves \eqref{eq:crit-ratio}.

We now move spheres simultaneously about all centers. For $c\in\R^n$,
$\mu>0$ and $x\ne c$, let
\[
 x^{c,\mu}=c+\frac{\mu^2(x-c)}{|x-c|^2},\qquad
 u_{c,\mu}(x)=\left(\frac{\mu}{|x-c|}\right)^du(x^{c,\mu}).
\]
We show that for $\mu$ small,
\begin{equation}\label{eq:crit-spheres}
 w_{c,\mu}(x):=u_{c,\mu}(x)-u(x)\leqslant0
 \qquad\text{for all }c\in\R^n,\quad |x-c|>\mu.
\end{equation}
For $y=x^{c,\mu}$ and $a=\frac{\mu}{|x-c|}<1$, we have
$r=|x-y|=\mu(a^{-1}-a)$. Conversely, given $x\ne y$, choose $c$
on the ray from $x$ through $y$, beyond $y$, with $|x-c||y-c|=\mu^2$.
Thus \eqref{eq:crit-spheres} is equivalent to
\begin{equation}\label{eq:crit-pair}
 h(y)-h(x)\leqslant H_\mu(r):=
 d\log\frac{r+\sqrt{r^2+4\mu^2}}{2\mu},\qquad x,y\in\R^n.
\end{equation}
By \eqref{eq:crit-ratio}, $(\frac{u(y)}{u(x)})^{1/d}\leqslant1+Cr$.
Indeed, for $r\leqslant1$ this follows from $|\nabla h|\leqslant C$,
and for $r\geqslant1$ from the first inequality in \eqref{eq:crit-ratio}.
Since $e^{H_\mu(r)/d}\geqslant1+r/(2\mu)$, \eqref{eq:crit-pair}
holds for $2C\mu\leqslant1$.

Let $$\lambda:=\sup\{R>0:\text{for any } 0<\mu\leqslant R,\eqref{eq:crit-spheres} \text{ holds} \}.$$ 
We claim that $\lambda=\infty$. Suppose otherwise.
Then \eqref{eq:crit-pair} holds at $\mu=\lambda$ by continuity,
but fails for some $\mu_j\to\lambda$. Thus there exist $x_j\ne y_j$
such that
\begin{equation}\label{eq:crit-failure}
 h(y_j)-h(x_j)>H_{\mu_j}(r_j),\qquad r_j=|x_j-y_j|.
\end{equation}

Passing to a subsequence, we may assume that $r_j\to\infty$ or
$\{r_j\}$ is bounded. In either case $\liminf_j u(y_j)>0$.
Indeed, if $r_j\to\infty$, then \eqref{eq:crit-failure} and
$e^{\frac{H_{\mu_j}(r_j)}{d}}\geqslant \frac{r_j}{\mu_j}$ imply
\begin{equation}\label{est:seq}
 r_j^du(x_j)\leqslant Cu(y_j).
\end{equation}
For $1\leqslant L<r_j/2$, Lemma~\ref{lem:kernel} gives
\[
 r_j^d\mathcal Z(x_j-z)\geqslant
 \begin{cases}
 c,& |z-y_j|\leqslant L,\\
 cL^d\mathcal Z(y_j-z),& |z-y_j|>L.
 \end{cases}
\]
Using \eqref{est:seq}, we obtain
\[
\begin{aligned}
&\int_{B_L(y_j)}u(z)^p\,dz+L^d\int_{\mathbb R^n\setminus B_L(y_j)}
\mathcal Z(y_j-z)u(z)^p\,dz\leqslant Cr_j^du(x_j)
\leqslant Cu(y_j).
\end{aligned}
\]
On the other hand, by \eqref{eq:crit-ratio},
$u(z)\leqslant C_Lu(y_j)$ in $B_L(y_j)$.
Then, we obtain
\begin{equation}\label{eq:crit-escape}
 \int_{B_L(y_j)}u^p\dd z\leqslant Cu(y_j),\qquad
 u(y_j)\leqslant C_Lu(y_j)^p+CL^{-d}u(y_j),
\end{equation}
where $C$ is independent of $j,L$. Fixing $L$ with $CL^{-d}<\frac 12$
gives the desired bound.

If $r_j,\mu_j\leqslant M$, we use $H_\mu'(r)=\frac  {d}{\sqrt{4\mu^2+r^2}}$
and apply \eqref{eq:crit-ratio} on $[x_j,y_j]$. By \eqref{eq:crit-failure},
\[
 \frac d{\sqrt5 M}\leqslant\frac{H_{\mu_j}(r_j)}{r_j}
 <\sup_{[x_j,y_j]}|\nabla h|
 \leqslant C_{L,M}u(y_j)^{p-1}+\frac CL.
\]
Taking $\frac C L<\frac {d}{2\sqrt5 M}$ proves the claim.

By Lemma~\ref{lem:regularity}, we may pass to a subsequence such that
\[
 u_j:=u(y_j+\cdot)\longrightarrow v\quad\text{in }C^1_{\mathrm{loc}}(\R^n).
\]
As $v(0)>0$, \eqref{eq:crit-ratio} gives $v>0$.
Since the $u_j$ are uniformly bounded and $\mathcal L\phi\in L^1(\R^n)$
for $\phi\in C_c^\infty(\R^n)$, the dominated convergence theorem gives
$\mathcal Lv=v^p$ in distributions. Lemma~\ref{lem:regularity}
yields $|\nabla v|\leqslant C$ and then, as $v^p$ is Lipschitz,
$v\in C^{2,\theta}(\R^n)$.

If $r_j\to\infty$, letting first $j\to\infty$ and then $L\to\infty$
in \eqref{eq:crit-escape} gives $\int_{\R^n}v^p\dd x\leqslant Cv(0)$.
Thus $f=v^p\in L^1(\R^n)$ and $\int_{\R^n}fv\dd x<\infty$.

Set $J(r)=-r\mathcal Z'(r)$ and $G=d\mathcal Z-J$.
Apply Lemma~\ref{lem:localized-pohozaev} with $R=1$ and
$X_\rho(x)=x\chi(\frac{x}{\rho})$, where $\chi\in C_c^\infty(\R^n)$
equals one near zero. As $\rho\to\infty$, $\operatorname{div}X_\rho$
and $\Phi_{X_\rho}$ are uniformly bounded and tend to $n$ and $1$ a.e.
Since $|J|+|G|\leqslant C\mathcal Z$ and $v=\mathcal Z*f$,
we have
\[
 \int_{\R^n}f(J*f)\dd x=\frac{2n}{p+1}\int_{\R^n}fv\dd x
 =d\int_{\R^n}fv\dd x.
\]
Let $f_T=f\mathbf1_{B_T}$. Since $\widehat f_T\to\widehat f$
uniformly, \eqref{sc:eq:multiplier}, \eqref{sc:eq:positive-form}
and the Fatou lemma give
\[
\begin{aligned}
 0=\int_{\R^n}f(G*f)\dd x
 &=\lim_{T\to\infty}\int_{\R^n}f_T(G*f_T)\dd x\\
 &=\lim_{T\to\infty}\frac1{(2\pi)^n}
   \int_{\R^n}\widehat G|\widehat f_T|^2\dd\xi
 \geqslant\frac1{(2\pi)^n}\int_{\R^n}\widehat G|\widehat f|^2\dd\xi>0.
\end{aligned}
\]
 This contradiction shows
that $\{r_j\}$ is bounded.

We may now assume $\xi_j=x_j-y_j\to\xi$. Let $g_j=\log u_j$
and $g=\log v$. Passing to the limit in \eqref{eq:crit-pair}
at $\mu=\lambda$ gives
\begin{equation}\label{eq:direct-pair}
 |g(y)-g(x)|\leqslant H_\lambda(|x-y|),\qquad
 |\nabla g|\leqslant H_\lambda'(0)=\frac d{2\lambda}=:k.
\end{equation}
By \eqref{eq:crit-failure} and \eqref{eq:crit-pair},
\[
 H_{\mu_j}(r_j)<g_j(0)-g_j(\xi_j)\leqslant H_\lambda(r_j).
\]
If $\xi\ne0$, then $g(0)-g(\xi)=H_\lambda(|\xi|)$.
If $\xi=0$,  using $g_j\to g$ in
$C^1_{\mathrm{loc}}(\R^n)$, we get
$$k\leqslant\lim_j\sup_{[0,\xi_j]}|\nabla g_j|=|\nabla g(0)|\leqslant k.$$

Next, let $Q=\frac{\Delta v}{v}=\Delta g+|\nabla g|^2$.
For $c\in\R^n$, denote
\[
 E=\R^n\setminus\overline{B_\lambda(c)},\quad
 a_z=\frac\lambda{|z-c|},\quad z^*=z^{c,\lambda},\quad
 V(z)=a_z^dv(z^*),\quad w=V-v.
\]
Then $w\leqslant0$ in $E$ by \eqref{eq:direct-pair} and
$w(z^*)=-a_z^{-d}w(z)$. Since $a_z^d=\lambda^d|z-c|^{2s-n}$ is a constant
multiple of the fundamental solution of $(-\Delta)^s$ with pole at $c$
(see Bucur~\cite[Theorem~2.3]{Bucur}), we have $(-\Delta)^s(a_z^d)=0$
for $z\ne c$.
Using $|z^*-y^*|=a_za_y|z-y|$ and $|\det D_y y^*|=a_y^{2n}$, we get
\[
 (-\Delta)^s V(z)=c_{n,s}\int_{\R^n}a_y^d
 \frac{v(z^*)-v(y^*)}{|z-y|^q}\dd y
 =a_z^q[(-\Delta)^sv](z^*).
\]
The integral converges absolutely since $2s<1$ and $d<n$.
As $dp=q$ and $q-d=4s$, it follows that
\begin{equation}\label{eq:direct-kelvin}
\begin{aligned}
 (-\Delta)^sw(z)&=V(z)^p-v(z)^p+a_z^q\Delta v(z^*)-\Delta v(z)\\
 &=V(z)^p-v(z)^p+a_z^{4s}V(z)Q(z^*)-v(z)Q(z).
\end{aligned}
\end{equation}

Suppose first that $\xi\ne0$. Let $x=\xi$, $y=0$, $r=|x-y|$
and choose $c$ so that $x\in E$ and $y=x^*$.
Since $g(y)-g(x)=H_\lambda(r)=-d\log a_x$, we have
$V(x)=v(x)$, so $w(x)=\max_E w=0$. For $z\in E$,
\[
 |x-z^*|^2-a_z^2|x-z|^2=(1-a_z^2)(|x-c|^2-\lambda^2)>0.
\]
Inverting the integral over $B_\lambda(c)$ and using $2n-d=q$ gives
\begin{equation}\label{eq:fractional-contact}
 (-\Delta)^sw(x)=-c_{n,s}\int_E\left(\frac1{|x-z|^q}
 -\frac{a_z^q}{|x-z^*|^q}\right)w(z)\dd z\geqslant0.
\end{equation}
With $\beta=a_x^{2s}$, \eqref{eq:direct-kelvin} and
\eqref{eq:fractional-contact} yield
\begin{equation}\label{eq:contact-upper}
 Q(x)-\beta^2Q(y)\leqslant0.
\end{equation}

On the other hand, by \eqref{eq:direct-pair},
$\Phi(X,Y)=g(X)-g(Y)+H_\lambda(|X-Y|)$ attains its minimum at $(x,y)$.
Thus $\nabla g(x)=\nabla g(y)=-H_\lambda'(r)\frac{x-y}{r}$, whence
\begin{equation}\label{eq:contact-gradient}
 |\nabla g(x)|^2-\beta^2|\nabla g(y)|^2=(1-\beta^2)H_\lambda'(r)^2.
\end{equation}
For $z\mapsto\Phi(x+z,y+\beta z)$, we have
\begin{equation}\label{eq:contact-laplacian}
 \Delta g(x)-\beta^2\Delta g(y)\geqslant
 -(1-\beta)^2\left(H_\lambda''(r)+\frac{n-1}r H_\lambda'(r)\right).
\end{equation}
Since $H_\lambda''(r)<0$, \eqref{eq:contact-gradient} and
\eqref{eq:contact-laplacian} imply
\begin{equation}\label{eq:contact-lower}
 Q(x)-\beta^2Q(y)\geqslant\frac{(1-\beta^2)H_\lambda'(r)}r
 \left(rH_\lambda'(r)-(n-1)\frac{1-\beta}{1+\beta}\right).
\end{equation}
But $r=\lambda(a_x^{-1}-a_x)$, $d>n-1$ and $0<a_x^2<\beta<1$, so
\[
 rH_\lambda'(r)=d\frac{1-a_x^2}{1+a_x^2}
 >(n-1)\frac{1-\beta}{1+\beta}.
\]
Thus \eqref{eq:contact-lower} contradicts \eqref{eq:contact-upper}.

It remains to consider $\xi=0$. We first note that $v\in C^3(\R^n)$.
Indeed, $|\nabla v|\leqslant kv$ by \eqref{eq:direct-pair}, so
$|D^2(v^p)|\leqslant pv^{p-1}|D^2v|+p(p-1)k^2v^p\leqslant C$.
The assertion follows by applying Lemma~\ref{lem:regularity}
to $\mathcal L(\partial_i v)=\partial_i(v^p)$.

Choose $e\in\mathbb S^{n-1}$ with $\nabla g(0)=-ke$ and take
$c=-\lambda e$. Then $0\in\partial B_\lambda(c)$. For $|t|<\lambda$, we have $a_{te}=\lambda/(\lambda+t)$
and $(te)^*=-ta_{te}e$ . Hence
\[
 \partial_e w(0)=-2\partial_e v(0)-\frac d\lambda v(0)
 =\left(2k-\frac d\lambda\right)v(0)=0.
\]
Since $w=0$ on the sphere, $\nabla w(0)=0$ and $w(z)=O(|z|^2)$ as $|z|\to0$.

Take $\chi\in C_c^\infty(B_{\lambda/2})$ equal to one near zero.
Since $2s<1$ and $\nabla w(z)=O(|z|)$ as $z\to0$,
we have
\[
\begin{aligned}
\partial_e(-\Delta)^s(\chi w)(0)
&=-c_{n,s}\int_{\R^n}
\frac{\partial_e(\chi w)(z)}{|z|^q}\,dz=-c_{n,s}q\int_{\R^n}
\frac{(z\cdot e)\chi(z)w(z)}{|z|^{q+2}}\,dz.
\end{aligned}
\]
Since $(1-\chi)w$ vanishes near the origin, we have
\[
\partial_e(-\Delta)^s((1-\chi)w)(0)
=-c_{n,s}q\int_{\R^n}
\frac{(z\cdot e)(1-\chi(z))w(z)}{|z|^{q+2}}\,dz.
\]
Adding the above two identities and inverting in
$\partial B_\lambda(c)$, we obtain, by
$|z^*|=a_z|z|$ and
$(z-a_z^{-2}z^*)\cdot e=(|z-c|^2-\lambda^2)/\lambda$,
\[
\begin{aligned}
\partial_e(-\Delta)^sw(0)
&=-c_{n,s}q\int_{\R^n}
\frac{(z\cdot e)w(z)}{|z|^{q+2}}\,dz=-\frac{c_{n,s}q}{\lambda}\int_E
\frac{(|z-c|^2-\lambda^2)w(z)}{|z|^{q+2}}\,dz
\geqslant0.
\end{aligned}
\]
Since $V(0)=v(0)$ and $\partial_e V(0)=\partial_e v(0)$,
 \eqref{eq:direct-kelvin} gives
\[
 \partial_e(-\Delta)^sw(0)
 =-2v(0)\partial_e Q(0)-\frac{4s}{\lambda}v(0)Q(0).
\]
Thus, with $b=\frac{s}{\lambda}$,
\begin{equation}\label{eq:normal-upper}
 \partial_e Q(0)+2bQ(0)\leqslant0.
\end{equation}

By \eqref{eq:direct-pair}, $P(z)=(e+bz)\cdot\nabla g(z)+k|e+bz|$
satisfies $P(z)\geqslant P(0)=0$. Thus
\[
 0\leqslant\Delta P(0)=\partial_e\Delta g(0)+2b\Delta g(0)+(n-1)kb^2.
\]
Since $|\nabla g|^2$ attains its maximum $k^2$ at zero,
$\partial_e|\nabla g|^2(0)=0$. Recalling that $Q=\Delta g+|\nabla g|^2$,
we obtain
\[
 \partial_e Q(0)+2bQ(0)\geqslant2bk^2-(n-1)kb^2
 =\frac{ks}{\lambda^2}\bigl(d-(n-1)s\bigr)>0,
\]
which contradicts \eqref{eq:normal-upper}.

Therefore $\lambda=\infty$. Letting $\mu\to\infty$ in
\eqref{eq:crit-pair} gives $h(y)\leqslant h(x)$ for all $x,y\in\R^n$.
Hence $u$ is a positive constant, contrary to \eqref{eq:scalar}.
\end{proof}

\begin{proposition}\label{prop:critical-unrestricted}
If $p=p_s$ and $\frac{1}{2}\leqslant s<1$, equation \eqref{eq:scalar}
has no positive classical solution.
\end{proposition}
\begin{proof}
Suppose that $u$ is a positive classical solution of \eqref{eq:scalar}.
Let $p=p_s$ and $d=n-2s$, so that
\[
 d(p+1)=2n,\qquad d(p-1)=4s.
\]
By Lemma~\ref{sc:lem:potential}, $u=\mathcal Z*u^p$ in $\R^n$.
We use the method of moving spheres in integral form
(see Li~\cite{LiSpheres}). Since $\mathcal Z$ is not
homogeneous, we first compare its dilations.

For $c,r>0$, let
\[
 F_c(r)=c^d\mathcal Z(cr),\qquad
 G_0(r)=d\mathcal Z(r)+r\mathcal Z'(r).
\]
We claim that, for any \(0<c_1<c_2\) and \(0<r_1<r_2\),
\[
F_{c_2}(r_1)-F_{c_1}(r_1)
\geqslant F_{c_2}(r_2)-F_{c_1}(r_2)>0.
\] Indeed,
\begin{equation}\label{eq:ms-dilation}
 F_{c_2}(r)-F_{c_1}(r)
 =\int_{c_1}^{c_2}z^{d-1}G_0(zr)\,dz.
\end{equation}
It suffices to show that $G_0$ is positive and radially nonincreasing.
Let $\theta=1-s$ and $\beta=4s-2$. Since $\frac{1}{2}\leqslant s<1$,
we have $0\leqslant\beta<2<n$. By \eqref{sc:eq:multiplier} at $R=1$,
\begin{equation}\label{eq:ms-symbol}
 \widehat G_0(\xi)
 =\frac{(2-2s)|\xi|^2}{(|\xi|^2+|\xi|^{2s})^2}
 =2\theta|\xi|^{-\beta}(1+|\xi|^{2\theta})^{-2}.
\end{equation}
Let $P_t$ be the heat kernel of $(-\Delta)^\theta$ and set
\[
 q(x)=\int_0^\infty te^{-t}P_t(x)\,dt.
\]
By the properties of $P_t$ in \cite[Section~2]{VazquezHeat}, $q$ is
positive, radially nonincreasing and has integral one. Moreover,
\[
 \widehat q(\xi)=\int_0^\infty te^{-t(1+|\xi|^{2\theta})}\,dt
 =\frac{1}{(1+|\xi|^{2\theta})^2}.
\]
For $0<\beta<2$, let $I_\beta$ be the Riesz kernel normalized by
$\widehat{I_\beta}(\xi)=|\xi|^{-\beta}$. Then
$\widehat{I_\beta*q}=|\xi|^{-\beta}\widehat q$ in $\mathcal S'(\R^n)$.
Indeed, approximate $q$ in $L^1$ by smooth compactly supported functions.
For every Schwartz function $\varphi$, $I_\beta*\varphi$ is bounded
and $|\xi|^{-\beta}\varphi\in L^1$, so both sides pass to the limit.
It follows from \eqref{eq:ms-symbol} that
\[
 G_0=
 \begin{cases}
  2\theta q,&\beta=0,\\
  2\theta I_\beta*q,&0<\beta<2,
 \end{cases}
\]
as locally integrable functions. In the second case the convolution
is locally integrable because $q\in L^1$ and $I_\beta$ is locally
integrable and bounded outside $B_1$. It is positive and radially
nonincreasing, as is seen by writing both factors as integrals of
indicators of concentric balls. Thus $G_0$ is positive and nonincreasing
for $r>0$ by continuity, proving the claim by \eqref{eq:ms-dilation}.

For $\lambda>0$ and $x\ne0$, let
\[
 x^\lambda=\frac{\lambda^2x}{|x|^2},\qquad
 u_\lambda(x)=\left(\frac{\lambda}{|x|}\right)^d u(x^\lambda),
 \qquad w_\lambda=u-u_\lambda.
\]
We shall prove that
\begin{equation}\label{eq:ms-goal}
 w_\lambda(x)\geqslant0\qquad\text{for all }\lambda>0
 \text{ and }|x|>\lambda.
\end{equation}
For $|x|,|y|>\lambda$ and $x\ne y$, let
\[
 a=\frac{\lambda}{|x|},\qquad b=\frac{\lambda}{|y|},\qquad
 r=|x-y|,\qquad t=\frac{|x-y^\lambda|}{b}.
\]
Direct calculation gives
\[
 |x^\lambda-y|=at,\qquad |x^\lambda-y^\lambda|=abr,\qquad
 t^2-r^2=\frac{(|x|^2-\lambda^2)(|y|^2-\lambda^2)}{\lambda^2}>0.
\]
Since $|\det D_y y^\lambda|=b^{2n}$ and $2n-dp=d$, we have
$u(y^\lambda)^p|\det D_y y^\lambda|=b^d u_\lambda(y)^p$.
By \eqref{sc:eq:representation}, we obtain
\begin{equation}\label{eq:ms-inversion}
\begin{aligned}
 u(x)&=\int_{|y|>\lambda}
 \bigl[F_1(r)u(y)^p+F_b(t)u_\lambda(y)^p\bigr]\,dy,\\
 u_\lambda(x)&=\int_{|y|>\lambda}
 \bigl[F_a(t)u(y)^p+F_{ab}(r)u_\lambda(y)^p\bigr]\,dy.
\end{aligned}
\end{equation}

Let $P=F_1(r)-F_a(t)$ and $Q=F_b(t)-F_{ab}(r)$.
We show that $P+Q>0$, which will allow us to continue the comparison
at the critical exponent. Since $a<1$, $r<t$ and
$F_1=\mathcal Z$ is nonincreasing, $F_a(t)<F_1(t)\leqslant F_1(r)$. Hence
\begin{equation}\label{eq:ms-P}
 0<P\leqslant\mathcal Z(r)\leqslant Cr^{-d}.
\end{equation}
Since $F_1-F_{ab}$ is nonincreasing by \eqref{eq:ms-dilation}, we have
\begin{equation}\label{eq:ms-strict}
\begin{aligned}
 P+Q\geqslant F_1(t)-F_a(t)+F_b(t)-F_{ab}(t)>0,
\end{aligned}
\end{equation}
where the last inequality follows from $a<1$ and $ab<b$.
Subtracting the two identities in \eqref{eq:ms-inversion} gives
\begin{equation}\label{eq:ms-diff}
\begin{aligned}
 w_\lambda(x)
 &=\int_{|y|>\lambda}P\bigl(u(y)^p-u_\lambda(y)^p\bigr)\,dy+\int_{|y|>\lambda}(P+Q)u_\lambda(y)^p\,dy,\quad |x|>\lambda.
\end{aligned}
\end{equation}
Both integrals converge absolutely by \eqref{eq:ms-inversion},
\eqref{eq:ms-P} and $u_\lambda(y)^p\leqslant C_\lambda|y|^{-n-2s}$
for $|y|>\lambda$. By \eqref{eq:ms-strict}, the second integral is strictly positive.

We first prove \eqref{eq:ms-goal} for  $\lambda$ sufficiently small. Let
\[
 D_\lambda=\{x\in\R^n:|x|>\lambda,\ w_\lambda(x)<0\},\qquad
 w_\lambda^-(x)=
 \begin{cases}
 -w_\lambda(x),&x\in D_\lambda,\\
 0,&x\notin D_\lambda.
 \end{cases}
\]
Since $d(p+1)=2n$, inversion gives
\begin{equation}\label{eq:ms-norm}
 \int_{|y|>\lambda}u_\lambda(y)^{p+1}\,dy
 =\int_{|y|>\lambda}\left(\frac{\lambda}{|y|}\right)^{2n}
 u(y^\lambda)^{p+1}\,dy
 =\int_{B_\lambda}u(y)^{p+1}\,dy<\infty.
\end{equation}
In particular, $w_\lambda^-\in L^{p+1}(\R^n)$.
For $y\in D_\lambda$,
\[
 u_\lambda(y)^p-u(y)^p\leqslant p u_\lambda(y)^{p-1}w_\lambda^-(y).
\]
It follows from \eqref{eq:ms-P}--\eqref{eq:ms-diff} that
\[
 w_\lambda^-(x)\leqslant C\int_{D_\lambda}
 \frac{u_\lambda(y)^{p-1}w_\lambda^-(y)}{|x-y|^{n-2s}}\,dy,
 \qquad x\in\R^n.
\]
Since $p+1=\frac{2n}{n-2s}$ and $\frac{n(p-1)}{2s}=p+1$,
the Hardy--Littlewood--Sobolev inequality \cite{Lieb} and H\"older's inequality yield
\begin{equation}\label{eq:ms-contraction}
\begin{aligned}
 \|w_\lambda^-\|_{L^{p+1}(\R^n)}
 &\leqslant C\|u_\lambda^{p-1}w_\lambda^-\|_{L^{\frac{2n}{n+2s}}(D_\lambda)}\leqslant C\left(\int_{D_\lambda}u_\lambda^{p+1}\,dy\right)^{\frac{2s}{n}}
 \|w_\lambda^-\|_{L^{p+1}(\R^n)}.
\end{aligned}
\end{equation}
Here $C$ is independent of $\lambda$. By \eqref{eq:ms-norm},
\[
 \int_{D_\lambda}u_\lambda^{p+1}\,dy
 \leqslant\int_{B_\lambda}u^{p+1}\,dy\to0
 \qquad\text{as }\lambda\to0^+.
\]
Thus \eqref{eq:ms-contraction} and continuity give $w_\lambda\geqslant0$
on $\{|x|>\lambda\}$ for all sufficiently small $\lambda>0$.

We next show that the spheres can be moved to arbitrarily large radii. Let
\[
 \lambda_0=\sup\{\lambda>0:w_\mu(x)\geqslant0, \forall~
 0<\mu\leqslant\lambda,\ |x|>\mu\}.
\]
Suppose $\lambda_0<\infty$. By continuity, $w_{\lambda_0}\geqslant0$
for $|x|>\lambda_0$. Hence the first integral in \eqref{eq:ms-diff}
is nonnegative at $\lambda=\lambda_0$, and \eqref{eq:ms-strict} gives
\begin{equation}\label{eq:ms-stop}
 w_{\lambda_0}(x)>0\qquad\text{for }|x|>\lambda_0.
\end{equation}
For $\lambda_0\leqslant\lambda\leqslant\lambda_0+1$ and $|y|>\lambda$,
\[
 u_\lambda(y)^{p+1}\leqslant
 \frac{(\lambda_0+1)^{2n}\|u\|_{L^\infty(B_{\lambda_0+1})}^{p+1}}
 {|y|^{2n}}=:M(y).
\]
Since $M\in L^1(\R^n\setminus B_{\lambda_0})$, choose $L>\lambda_0+1$
and $0<\delta<1$ such that
\[
 C\left(\int_{\lambda_0<|y|<\lambda_0+\delta}M(y)\,dy
       +\int_{|y|>L}M(y)\,dy\right)^{\frac{2s}{n}}<1,
\]
where $C$ is the constant in \eqref{eq:ms-contraction}.
By \eqref{eq:ms-stop},
\[
 \min_{\lambda_0+\delta\leqslant|x|\leqslant L}w_{\lambda_0}(x)>0.
\]
By continuity in $(\lambda,x)$, there exists $0<\varepsilon<\delta$
such that, for $\lambda_0<\lambda<\lambda_0+\varepsilon$,
\[
 D_\lambda\subset
 \{y:\lambda_0<|y|<\lambda_0+\delta\}\cup\{y:|y|>L\}.
\]
Thus $C\bigl(\int_{D_\lambda}u_\lambda^{p+1}\,dy\bigr)^{\frac{2s}{n}}<1$.
By \eqref{eq:ms-contraction}, $w_\lambda^-=0$ for every such $\lambda$,
contrary to the definition of $\lambda_0$. Hence $\lambda_0=\infty$, proving \eqref{eq:ms-goal}.

Finally, by translation invariance, \eqref{eq:ms-goal} holds for every
center $z\in\R^n$. Thus, for $|x-z|>\lambda>0$,
\begin{equation}\label{eq:ms-arbitrary}
 u(x)\geqslant\left(\frac{\lambda}{|x-z|}\right)^d
 u\left(z+\frac{\lambda^2(x-z)}{|x-z|^2}\right).
\end{equation}
Given $x\ne y$ and $T>0$, let
\[
 e=\frac{x-y}{|x-y|},\qquad z_T=y-Te,\qquad
 \lambda_T^2=T(T+|x-y|).
\]
Then $|x-z_T|=T+|x-y|>\lambda_T$ and
$z_T+\frac{\lambda_T^2(x-z_T)}{|x-z_T|^2}=y$.
By \eqref{eq:ms-arbitrary},
\[
 u(x)\geqslant\left(\frac{T}{T+|x-y|}\right)^{\frac{d}{2}}u(y).
\]
Letting $T\to\infty$ gives $u(x)\geqslant u(y)$. Interchanging $x$ and $y$,
we conclude that $u$ is a positive constant, contrary to \eqref{eq:scalar}.
\end{proof}

\section{Existence of positive classical solutions}\label{scalar:existence}
For $p_s<p<p_1$, we obtain a solution of \eqref{eq:scalar} from a
maximizer of \eqref{eq:maximum}. When $p\geqslant p_1$, the integrability
condition on $\mathcal Z$ used in Lemma~\ref{prop:attainment} fails at
the origin. In this case we solve the perturbed Dirichlet problem
\eqref{sc:eq:existence-ball} on expanding balls. The normalization
$u_R(0)=1$ ensures that the limit is nontrivial.

\begin{proof}[Proof of Theorem~\ref{thm:supercritical}]

\medskip
\noindent
\textbf{\boldmath Case 1: $p_s<p<p_1$.}
Barrios, Del Pezzo and Quaas~\cite[Theorem~1.1]{BDQ} proved that
\eqref{eq:scalar} admits a positive, radially nonincreasing weak solution
\[
 u\in L^{p+1}(\R^n)\cap\dot H^1(\R^n)\cap\dot H^s(\R^n).
\]
As noted in \cite[Remark~2.1]{BDQ}, this solution is classical.
For completeness, we give a full proof using the dual variational
problem \eqref{eq:maximum}.

Since $\frac{n}{n-2s}<\frac{p+1}{2}<\frac{n}{n-2}$,
Lemma~\ref{lem:kernel} gives $\mathcal Z\in L^{\frac{p+1}{2}}(\R^n)$.
Let $a=\frac{p+1}{p}$. By Lemma~\ref{prop:attainment}, there exists a
nonnegative, radially nonincreasing function $f$ such that
\[
 \|f\|_{L^a(\R^n)}=1,\qquad \mathcal B(f)=M>0.
\]
For any $\phi\in C_c^\infty(\R^n)$, the maximality of $f$ and the
symmetry of $\mathcal Z$ give
\[
 \begin{aligned}
 0&=\left.\frac{d}{dt}\right|_{t=0}
     \frac{\mathcal B(f+t\phi)}{\|f+t\phi\|_{L^a(\R^n)}^2}=2\int_{\R^n}\bigl(\mathcal Z*f-Mf^{\frac{1}{p}}\bigr)\phi\,dx.
 \end{aligned}
\]
Hence $\mathcal Z*f=Mf^{\frac{1}{p}}$ almost everywhere. Let
\[
 u=M^{-\frac{1}{p-1}}f^{\frac{1}{p}}.
\]
Then $u$ is radially nonincreasing, $u\in L^{p+1}(\R^n)$ and
\[
 \mathcal Z*u^p
 =M^{-\frac{p}{p-1}}\mathcal Z*f
 =M^{-\frac{1}{p-1}}f^{\frac{1}{p}}=u
 \quad\text{a.e. in }\R^n.
\]

It remains to verify that $u$ is a positive classical solution.
By Proposition~\ref{prop:boundedness}, $u\in L^\infty(\R^n)$, and hence
$u\in\mathcal L_s$. Lemma~\ref{sc:lem:potential} gives
$\mathcal Lu=u^p$ in the distributional sense.
By \eqref{eq:C1-estimate}, $\nabla u$ is bounded. Since $p>1$,
\[
 \|\nabla(u^p)\|_\infty
 \leqslant p\|u\|_\infty^{p-1}\|\nabla u\|_\infty<\infty.
\]
It follows from \eqref{eq:C2-estimate} that $u\in C^{2,\theta}(\R^n)$
for every $0<\theta<1$. Thus \eqref{eq:scalar} holds pointwise.
Moreover, by \eqref{sc:eq:representation},
\[
 u(x)=\int_{\R^n}\mathcal Z(x-y)u(y)^p\,dy>0
 \quad\text{for every }x\in\R^n,
\]
since $\mathcal Z>0$ and $u\not\equiv0$.

\textbf{\boldmath Case 2: $p\pmb{\geqslant}p_1$.}
In this case, $\mathcal Z\notin L^{\frac{p+1}{2}}(B_1)$ by
Lemma~\ref{lem:kernel}. Moreover, the Dirichlet problem for
$\mathcal Lu=u^p$ in $B_R$ with zero exterior data has no nontrivial
bounded nonnegative weak solution
\cite[Theorem~1.3]{RS}.
We therefore introduce a linear term. For each $R\geqslant1$, we seek
$\lambda_R\in(0,\lambda_1(R))$ and a weak solution $u_R$ of
\begin{equation}\label{sc:eq:existence-ball}
 \begin{cases}
 \mathcal Lu_R=u_R^p+\lambda_Ru_R,\quad u_R>0
     &\text{in }B_R,\\
 u_R=0 &\text{in }\R^n\setminus B_R,
 \end{cases}
 \qquad \|u_R\|_{L^\infty(\R^n)}=1,
\end{equation}
where $\lambda_1(R)$ is the first Dirichlet eigenvalue of $\mathcal L$
in $B_R$. We shall show that $u_R(0)=1$ and $\lambda_R\to0$ as
$R\to\infty$. 

We first use the Leray--Schauder degree to solve \eqref{sc:eq:existence-ball}. Fix $R\geqslant1$ and extend functions in
$H_0^1(B_R)$ by zero outside $B_R$. Let
\[
 \mathcal E(v,\phi)=\int_{\R^n}\nabla v\cdot\nabla\phi\,dx
 +\frac{c_{n,s}}{2}\iint_{\R^n\times\R^n}
 \frac{(v(x)-v(y))(\phi(x)-\phi(y))}{|x-y|^{n+2s}}\,dx\,dy.
\]
For each $g\in C(\overline B_R)$, the Lax--Milgram theorem gives
a unique $T_Rg\in H_0^1(B_R)$ satisfying
\[
 \mathcal E(T_Rg,\phi)=\int_{B_R}g\phi\,dx
 \qquad\text{for all }\phi\in H_0^1(B_R).
\]
We show that $T_R$ is compact from $C(\overline B_R)$ into
\[
 X_R=\{v\in C(\overline B_R):v=0\text{ on }\partial B_R\},
 \qquad \|v\|_{X_R}=\|v\|_\infty.
\]
Fix $0<\gamma<\min\{1,2-2s\}$. Since the source $(x,t)\mapsto g(x)$
is bounded, \cite[Theorem~1.3]{SVWZ} gives
$T_Rg\in C^{1,\gamma}(\overline B_R)$, with zero boundary values by
the trace theorem. The linear map
$T_R:C(\overline B_R)\to C^{1,\gamma}(\overline B_R)$
has closed graph, since $g_j\to g$ uniformly implies
$T_Rg_j\to T_Rg$ in $H_0^1(B_R)$ by coercivity. The closed graph
theorem and the Arzel\`a--Ascoli theorem therefore give compactness
into $X_R$.

If $g\geqslant0$, testing with $v_-=\max\{-v,0\}$ for $v=T_Rg$ gives
$0\leqslant\mathcal E(v,v_-)\leqslant-\mathcal E(v_-,v_-)$.
Thus $T_R$ preserves order. If also $g\not\equiv0$, choose
$0\not\equiv g_0\in C_c^\infty(B_R)$ with $0\leqslant g_0\leqslant g$.
Then $v_0=T_Rg_0$ is nonnegative, nonzero and belongs to $C^2(B_R)$
by \cite[Theorem~1.5]{SVWZ}. At an interior zero we would have
$-\Delta v_0\leqslant0$ and $(-\Delta)^sv_0<0$, contradicting
$\mathcal Lv_0=g_0$. Hence $T_Rg\geqslant v_0>0$ in $B_R$.

By the Poincar\'e inequality and the Rellich compactness theorem,
\[
 \lambda_1(R)=\min_{0\ne v\in H_0^1(B_R)}
 \frac{\mathcal E(v,v)}{\displaystyle\int_{B_R}v^2\,dx}>0.
\]
Since $\mathcal E(|v|,|v|)\leqslant\mathcal E(v,v)$, we may choose a
first eigenfunction $\phi_R\geqslant0$ with $\|\phi_R\|_{L^2(B_R)}=1$.
For $0\leqslant\lambda\leqslant\lambda_1(R)$, let
\[
 F_\lambda(v)=T_R\bigl(\lambda v_++(v_+)^p\bigr),\qquad
 \mathcal U_R=\{v\in X_R:\|v\|_\infty<1\},
\]
where $v_+=\max\{v,0\}$. The maps $F_\lambda$ form a compact homotopy.
We compute the degree of $I-F_\lambda$
on $\mathcal U_R$ at the two endpoints.

If $v=tF_0(v)$ for some $0<t\leqslant1$ and $v\ne0$, then $v>0$
in $B_R$ and $w=t^{\frac{1}{p-1}}v$ satisfies
\[
 \mathcal Lw=w^p\quad\text{in }B_R,\qquad
 w=0\quad\text{in }\R^n\setminus B_R.
\]
This contradicts \cite[Theorem~1.3]{RS}. Hence $I-tF_0$ has no zero
on $\partial\mathcal U_R$ for $0\leqslant t\leqslant1$, and
\[
 \deg_{\mathrm{LS}}(I-F_0,\mathcal U_R,0)
 =\deg_{\mathrm{LS}}(I,\mathcal U_R,0)=1.
\]

If
$v=F_{\lambda_1(R)}(v)+\tau T_R1$ for some $\tau\geqslant0$,
then
\[
 v=T_R\bigl(\lambda_1(R)v_++(v_+)^p+\tau\bigr)\geqslant0.
\]
Testing with $\phi_R$, we obtain
\[
 \int_{B_R}(v^p+\tau)\phi_R\,dx
 =\mathcal E(v,\phi_R)
 -\lambda_1(R)\int_{B_R}v\phi_R\,dx=0.
\]
Since $v>0$ in $B_R$ whenever $v\not\equiv0$,
we deduce that $\tau=0$ and $v\equiv0$.
Hence, by homotopy invariance,
\[
 \deg_{\mathrm{LS}}(I-F_{\lambda_1(R)},\mathcal U_R,0)
 =\deg_{\mathrm{LS}}(I-F_{\lambda_1(R)}-T_R1,\mathcal U_R,0)=0,
\]
where the last equality follows from the nonexistence
of solutions for $\tau=1$.
If $I-F_\lambda$ had no zero on $\partial\mathcal U_R$ for any
$\lambda\in[0,\lambda_1(R)]$, its degree would be constant in $\lambda$.
Consequently, there exist $\lambda_R\in(0,\lambda_1(R))$ and
$u_R\in\partial\mathcal U_R$ such that $u_R=F_{\lambda_R}(u_R)$.
Since $\|u_R\|_\infty=1$, the positivity of $T_R$ gives
$u_R>0$ in $B_R$. Thus $u_R$ solves \eqref{sc:eq:existence-ball}.
The zero extension of $u_R$ is continuous on $\R^n$ and
$t\mapsto\lambda_R t_++(t_+)^p$ is locally Lipschitz on $\R$.
Applying \cite[Theorem~1.1]{BVDV} in every direction shows that
$u_R$ is radial and decreasing in $|x|$. In particular,
\[
 u_R(0)=\|u_R\|_\infty=1.
\]

We next show that $\lambda_R\to0$. Take $0\ne\eta\in C_c^\infty(B_1)$
and let $\eta_R(x)=\eta\bigl(\frac{x}{R}\bigr)$. A change of variables
in the Rayleigh quotient gives
\[
 \begin{aligned}
 0<\lambda_R<\lambda_1(R)
 &\leqslant\frac{\mathcal E(\eta_R,\eta_R)}
                 {\displaystyle\int_{B_R}\eta_R^2\,dx}=\frac{R^{n-2}\|\nabla\eta\|_{L^2(\R^n)}^2+
          R^{n-2s}\|(-\Delta)^{\frac{s}{2}}\eta\|_{L^2(\R^n)}^2}
         {R^n\|\eta\|_{L^2(B_1)}^2}\\
 &\leqslant C(R^{-2}+R^{-2s})\to0
 \qquad\text{as }R\to\infty.
 \end{aligned}
\]

Finally, we pass to the limit in \eqref{sc:eq:existence-ball}.
Fix $L>0$ and let $R>L+1$. Since $0\leqslant u_R\leqslant1$ and
$t\mapsto(t_+)^p+\lambda_Rt_+$ is uniformly Lipschitz on $[-1,1]$,
the interior estimate in \cite[Theorem~1.5]{SVWZ}, applied on
$B_L\subset B_{L+1}$, gives
\[
 \|u_R\|_{C^{2,\theta}(\overline B_L)}\leqslant C_{L,\theta},
 \qquad 0<\theta<1,
\]
with $C_{L,\theta}$ independent of $R$. By the Arzel\`a--Ascoli theorem
and a diagonal argument, there exists a sequence $R_j\to\infty$ such that
\[
 u_{R_j}\to u\quad\text{in }C^2_{\mathrm{loc}}(\R^n).
\]
The limit $u$ is radially nonincreasing and satisfies
$0\leqslant u\leqslant1$ and $u(0)=1$. In particular, $u\in\mathcal L_s$.

For each fixed $x\in\R^n$, we have $\Delta u_{R_j}(x)\to\Delta u(x)$.
To pass to the limit in the nonlocal term, observe that for all sufficiently
large $j$,
\[
 \frac{|2u_{R_j}(x)-u_{R_j}(x+z)-u_{R_j}(x-z)|}{|z|^{n+2s}}
 \leqslant C_x\frac{\min\{|z|^2,1\}}{|z|^{n+2s}}
 \in L^1(\R^n,dz).
\]
Here we used the local $C^2$ bound for $|z|\leqslant1$ and
$\|u_{R_j}\|_\infty=1$ for $|z|>1$.
The dominated convergence theorem yields
$(-\Delta)^su_{R_j}(x)\to(-\Delta)^su(x)$.
Since $\lambda_{R_j}\to0$, it follows from \eqref{sc:eq:existence-ball} that
\[
 -\Delta u(x)+(-\Delta)^su(x)=u(x)^p
 \qquad\text{for every }x\in\R^n.
\]

If $u(x_0)=0$ for some $x_0\in\R^n$, then $-\Delta u(x_0)\leqslant0$.
Moreover, since $u\geqslant0$ and $u(0)=1$,
\[
 (-\Delta)^su(x_0)
 =-c_{n,s}\int_{\R^n}\frac{u(y)}{|x_0-y|^{n+2s}}\,dy<0.
\]
This contradicts $\mathcal Lu(x_0)=u(x_0)^p=0$. Thus $u>0$ in $\R^n$.
\end{proof}

\section{Finite energy threshold of positive classical solutions}\label{scalar:integrability}
To derive the Pohozaev identity \eqref{eq:global-pohozaev} from
Lemma~\ref{lem:localized-pohozaev}, we need to show that a positive classical
solution $u$ of finite energy belongs to $L^{p+1}(\R^n)$. For $p>p_1$,
this does not follow from the Sobolev inequality. We obtain the required
integrability by truncating $u^p$ in \eqref{sc:eq:representation}.

\begin{proof}[Proof of Theorem~\ref{thm:finite-energy}]

Let $u$ be any positive classical solution of \eqref{eq:scalar}. By Theorems~\ref{thm:single-main} and~\ref{thm:single-critical}, we have $p>p_s$.
By Lemma~\ref{sc:lem:potential}, $u=\mathcal Z*u^p$ in $\R^n$.
We first prove that \[
u\in\mathcal D
\quad\Longleftrightarrow\quad
u\in L^{p+1}(\mathbb R^n).
\]
Set $W(\xi)=|\xi|^2+|\xi|^{2s}$. For any $v\in\mathcal D$, the Plancherel identity gives
\[
\|v\|_{\mathcal D}^2
=\frac1{(2\pi)^n}\int_{\mathbb R^n}
W(\xi)|\widehat v(\xi)|^2\,d\xi.
\]

We approximate $u$ by potentials of compactly supported functions.
For $R>0$, let
\[
 f_R=u^p\mathbf1_{B_R},\qquad w_R=\mathcal Z*f_R.
\]
Since $\mathcal Z>0$, we have
\[
 0\leqslant w_R\leqslant w_T\leqslant u\quad (T>R),
 \qquad w_R(x)\to u(x)\quad\text{as }R\to\infty.
\]

For any bounded, compactly supported function $h$, we have
\[
 \|\mathcal Z*h\|_{\mathcal D}^2
 =\frac{1}{(2\pi)^n}\int_{\R^n}
 \frac{|\widehat h(\xi)|^2}{|\xi|^2+|\xi|^{2s}}\,d\xi
 \leqslant C\bigl(\|h\|_1^2+\|h\|_2^2\bigr).
\]
Since $\mathcal L(\mathcal Z*h)=h$, we obtain
\begin{equation}\label{eq:energy-pairing}
 \begin{aligned}
 \int_{\R^n}h\phi\,dx
 &=\int_{\R^n}\nabla(\mathcal Z*h)\cdot\nabla\phi\,dx+\int_{\R^n}(-\Delta)^{\frac{s}{2}}(\mathcal Z*h)
                   (-\Delta)^{\frac{s}{2}}\phi\,dx,~
 \phi\in\mathcal D.
 \end{aligned}
\end{equation}
Indeed, \eqref{eq:energy-pairing} extends from $C_c^\infty(\R^n)$ to
$\mathcal D$ by density, since $h\in L^{\frac{2n}{n+2}}(\R^n)$ and
$\mathcal D\hookrightarrow L^{\frac{2n}{n-2}}(\R^n)$.

Suppose first that $u\in L^{p+1}(\R^n)$. Taking $h=f_T-f_R$ and
$\phi=w_T-w_R$ in \eqref{eq:energy-pairing}, we obtain, for $T>R$,
\[
 \begin{aligned}
 \|w_T-w_R\|_{\mathcal D}^2
 &=\int_{B_T\setminus B_R}u^p(w_T-w_R)\,dx\leqslant\int_{\R^n\setminus B_R}u^{p+1}\,dx\to0
 \quad\text{as }R\to\infty.
 \end{aligned}
\]
Thus $\{w_R\}$ is Cauchy in $\mathcal D$. By the Sobolev embedding
and the pointwise convergence of $w_R$, its limit is $u$. In particular,
\begin{equation}\label{eq:energy-strong}
 u\in\mathcal D,\qquad \|w_R-u\|_{\mathcal D}\to0.
\end{equation}
By \eqref{eq:energy-strong}, \eqref{eq:energy-pairing} with $h=f_R$ and
$\phi=w_R$, and the monotone convergence theorem, we obtain the energy identity
\begin{equation}\label{eq:energy-identity}
 \begin{aligned}
 \|\nabla u\|_2^2+\|(-\Delta)^{\frac{s}{2}}u\|_2^2
 &=\lim_{R\to\infty}\|w_R\|_{\mathcal D}^2=\lim_{R\to\infty}\int_{B_R}u^p w_R\,dx
 =\int_{\R^n}u^{p+1}\,dx.
 \end{aligned}
\end{equation}

Conversely, suppose that $u\in\mathcal D$. By \eqref{eq:energy-pairing}
with $h=f_R$ and $\phi=w_R$,
\[
 \|w_R\|_{\mathcal D}^2
 =\int_{B_R}u^p w_R\,dx\leqslant\int_{B_R}u^{p+1}\,dx.
\]
Taking $\phi=u$ in \eqref{eq:energy-pairing} and using the
Cauchy--Schwarz inequality, we find
\[
 \int_{B_R}u^{p+1}\,dx
 \leqslant\|u\|_{\mathcal D}\|w_R\|_{\mathcal D}
 \leqslant\|u\|_{\mathcal D}
 \left(\int_{B_R}u^{p+1}\,dx\right)^{\frac{1}{2}}.
\]
Hence $\int_{B_R}u^{p+1}\,dx\leqslant\|u\|_{\mathcal D}^2$ for every
$R>0$. Letting $R\to\infty$ yields $u\in L^{p+1}(\R^n)$.

We next derive the Pohozaev identity under the assumption
$M=\int_{\R^n}u^{p+1}\,dx<\infty$. The integral representation
\eqref{sc:eq:representation} gives
\begin{equation}\label{eq:energy-kernel-mass}
 \iint_{\R^n\times\R^n}\mathcal Z(|x-y|)u(x)^pu(y)^p\,dx\,dy
 =\int_{\R^n}u^p(\mathcal Z*u^p)\,dx=M.
\end{equation}
Choose $\eta\in C_c^\infty(\R^n)$ with $\eta=1$ on $B_1$ and let
$X_T(x)=x\eta\bigl(\frac{x}{T}\bigr)$. Taking $R=1$, $v=u$ and $X=X_T$ in \eqref{pohozaev}, we obtain
\[
 \frac{2}{p+1}\int_{\R^n}(\operatorname{div}X_T)u^{p+1}\,dx
 =\iint_{\R^n\times\R^n}
 \Phi_{X_T}(x,y)J(|x-y|)u(x)^pu(y)^p\,dx\,dy,
\]
where $J(r)=-r\mathcal Z'(r)$. Since $\|DX_T\|_\infty\leqslant C$
independently of $T$, for $x\ne y$ we have
\[
 |\operatorname{div}X_T(x)|+|\Phi_{X_T}(x,y)|\leqslant C,\qquad
 \operatorname{div}X_T(x)\to n,\qquad \Phi_{X_T}(x,y)\to1
 \quad\text{as }T\to\infty.
\]
By \eqref{eq:green-derivatives}, $|J|\leqslant C\mathcal Z$.
Thus \eqref{eq:energy-kernel-mass} and the dominated convergence theorem give
\begin{equation}\label{eq:energy-J}
 \frac{2n}{p+1}M
 =\iint_{\R^n\times\R^n}J(|x-y|)u(x)^pu(y)^p\,dx\,dy.
\end{equation}

Let $G=(n-2s)\mathcal Z-J$. Since $|G|\leqslant C\mathcal Z$,
we may again apply the dominated convergence theorem.
By \eqref{eq:energy-kernel-mass}, \eqref{eq:energy-J} and
\eqref{sc:eq:positive-form} at unit scale with $g=f_R$, we obtain
\begin{equation}\label{eq:energy-G}
 \begin{aligned}
 \left(n-2s-\frac{2n}{p+1}\right)M
 &=\iint_{\R^n\times\R^n}G(|x-y|)u(x)^pu(y)^p\,dx\,dy=\lim_{R\to\infty}\int_{\R^n}f_R(G*f_R)\,dx\\
 &=(2-2s)\lim_{R\to\infty}\|\nabla w_R\|_2^2=(2-2s)\|\nabla u\|_2^2,
 \end{aligned}
\end{equation}
where the last equality follows from \eqref{eq:energy-strong}.
Combining \eqref{eq:energy-identity} and \eqref{eq:energy-G} yields
the Pohozaev identity
\begin{equation}\label{eq:global-pohozaev}
 \frac{n-2}{2}\|\nabla u\|_2^2
 +\frac{n-2s}{2}\|(-\Delta)^{\frac{s}{2}}u\|_2^2
 =\frac{n}{p+1}\int_{\R^n}u^{p+1}\,dx.
\end{equation}

Finally, let $A=\|\nabla u\|_2^2$ and
$B=\|(-\Delta)^{\frac{s}{2}}u\|_2^2$. Both are positive by the Sobolev
inequalities, since $u\not\equiv0$. It follows from \eqref{eq:energy-identity}
and \eqref{eq:global-pohozaev} that
\[
 n-2<\frac{(n-2)A+(n-2s)B}{A+B}
 =\frac{2n}{p+1}<n-2s.
\]
Equivalently,
\[
 p_s=\frac{n+2s}{n-2s}<p<\frac{n+2}{n-2}=p_1.
\]
Conversely, for $p_s<p<p_1$, the solution constructed
in Case~1 of the proof of Theorem~\ref{thm:supercritical} belongs to
$L^{p+1}(\mathbb R^n)$ and hence to $\mathcal D$
by \eqref{eq:energy-strong}.
\end{proof}

\section*{Statement on the use of AI}

ChatGPT was used to assist with literature searches and suggest the main idea for the proof of
Lemma~\ref{lem:directional-integral}. 
The authors take full responsibility for the entire paper,
including all mathematical arguments and results.

\raggedbottom

\end{document}